\documentclass[11pt,reqno,oneside]{amsart}
\usepackage[letterpaper,textwidth=6.24in,textheight=9.00in,headheight=14pt,headsep=18pt,footskip=26pt,centering]{geometry}
\usepackage[T1]{fontenc}
\usepackage{lmodern,amssymb,mathtools,booktabs,enumitem,xcolor}
\usepackage[expansion=false]{microtype}
\definecolor{ink}{RGB}{22,64,92}
\usepackage[colorlinks=true,linkcolor=ink,citecolor=ink,urlcolor=ink,bookmarksnumbered=true,pdfdisplaydoctitle]{hyperref}
\hypersetup{pdftitle={Negative energy, Dirac capacity, and singular harmonic spinors},
	pdfsubject={A sharp mass inequality on spin complements, rigidity, and applications to toric ends}}
\setlist[enumerate]{label=\textup{(\roman*)},leftmargin=2em,itemsep=2pt,topsep=4pt}
\allowdisplaybreaks[2]
\newtheorem{theorem}{Theorem}[section]
\newtheorem{lemma}[theorem]{Lemma}
\newtheorem{prop}[theorem]{Proposition}
\newtheorem{cor}[theorem]{Corollary}
\theoremstyle{definition}
\newtheorem{question}[theorem]{Question}
\theoremstyle{remark}
\newtheorem{remark}[theorem]{Remark}
\newtheorem*{setting}{Standing assumptions}
\numberwithin{equation}{section}
\newcommand{\R}{\mathbb R}
\newcommand{\Z}{\mathbb Z}
\newcommand{\C}{\mathbb C}
\newcommand{\F}{\mathbb F_2}
\newcommand{\T}{\mathbb T}
\newcommand{\Cl}{\mathsf c}
\newcommand{\ip}[2]{\langle #1,#2\rangle}
\newcommand{\rip}[2]{\operatorname{Re}\langle #1,#2\rangle}
\newcommand{\nm}[1]{\lVert #1\rVert}
\newcommand{\K}{\mathcal K}
\newcommand{\Pp}{\mathcal P}
\newcommand{\Cc}{C^\infty_c}
\newcommand{\Dom}{\mathcal D}
\newcommand{\Ht}{\check H}
\newcommand{\HH}{\mathcal H}
\newcommand{\M}{\mathfrak m}
\newcommand{\Mref}{\mathfrak m_{\bar b}}
\newcommand{\dd}{\mathrm{d}}
\newcommand{\dv}{\,\dd V_g}
\newcommand{\da}{\,\dd A}
\newcommand{\dt}{\,\dd t}
\newcommand{\ds}{\,\dd s}
\newcommand{\tw}{\mathcal T}
\newcommand{\eps}{\varepsilon}
\newcommand{\ps}{\widetilde\psi_0}
\newcommand{\dsig}{D_{\min,\delta}}
\newcommand{\Dsig}{D_{\max,\delta}}
\DeclareMathOperator{\vol}{Vol}
\DeclareMathOperator{\area}{Area}
\DeclareMathOperator{\tr}{tr}
\DeclareMathOperator{\Ric}{Ric}
\DeclareMathOperator{\dive}{div}

\DeclareMathOperator{\PD}{PD}
\DeclareMathOperator{\Dcap}{Cap}
\DeclareMathOperator{\dist}{dist}

\DeclareMathOperator{\FP}{FP}
\newcommand{\arx}[1]{\href{https://arxiv.org/abs/#1}{arXiv:#1}}
\newcommand{\doititle}[2]{\href{https://doi.org/#1}{\emph{#2}}}
\title[Negative energy, Dirac capacity, and singular harmonic spinors]{Negative energy, Dirac capacity,\\ and singular harmonic spinors}
\author{Xianzhe Dai}
\address{
	Department of Mathematics, 
	University of Californai, Santa Barbara
	CA93106,
	USA}
\email{dai@math.ucsb.edu}
\begin{document}
	\begin{abstract}
For asymptotically Euclidean manifolds the positive mass theorem is now known in all dimensions without spin assumptions, but on ALE and ALF manifolds the mass can be negative even when the scalar curvature is nonnegative. Following an observation of the author \cite{Dai} for the Euclidean Reissner--Nordstr\"om metrics, we study negative mass as a consequence of an incompatibility between the spin structure of the interior and the spin structure at infinity that carries parallel spinors.
A spin structure supporting a parallel spinor at infinity may fail to extend over the interior. For a spin structure $\sigma$ on the complement of a compact set $\Sigma$, we define a capacity form on parallel spinors
at infinity by minimizing the squared Dirac norm. The dual problem maximizes flux over square-integrable harmonic spinors. For nonnegative scalar curvature we prove $\pi\mathfrak m\geq -(m-1)\Dcap_\sigma(\Sigma)/m$, where $m$ is the dimension,	$\mathfrak m$ is the mass relative to the parallel-spinor model and $\Dcap_\sigma(\Sigma)$ is the smallest eigenvalue of the capacity form. For a nonparabolic end, equality forces the metric to be conformal	to one carrying a parallel spinor away from the zeros of the minimizer. A smooth twisted bolt forces strict inequality. We prove sharpness for	$m\ge4$ by a smooth scalar-flat sequence and exhibit a singular metric attaining equality with negative mass. No multiple of bolt volume can	replace capacity. For toric four-manifolds we identify the bolts that	can contribute in a given spinor weight. We also construct harmonic spinors with prescribed asymptotics and derive two renormalized energy	identities.
	\end{abstract}
	\maketitle


\setcounter{tocdepth}{2}
\tableofcontents

\section{Introduction}\label{sec:intro}

The positive mass theorem asserts that a complete asymptotically Euclidean (AE) manifold of dimension $n\ge3$ with nonnegative scalar curvature has nonnegative ADM mass, and that the mass vanishes only for Euclidean space. Schoen and Yau proved it by minimal hypersurfaces, first in dimension three \cite{SY} and then, by a dimension-descent argument, in dimensions $3\le n\le7$ \cite{SYdim}; Witten gave a proof for spin manifolds in all dimensions using harmonic spinors \cite{Witten}, made rigorous by Parker--Taubes \cite{PT} and Bartnik \cite{Bartnik}. Removing both restrictions occupied the following decades. Schoen--Yau \cite{SY17} and Lohkamp \cite{Lohkamp} proposed arguments in all dimensions; Chodosh, Mantoulidis, Schulze and Wang reached dimension $11$ through generic regularity of minimizing hypersurfaces \cite{CMSW}, and Bi, Hao, He, Shi and Zhu dimension $19$ \cite{BHHSZ}. Very recently Brendle and Wang introduced an inductive dimension-descent scheme, using the shielding principle of Lesourd--Unger--Yau \cite{LUY}, which proves the Riemannian positive mass theorem for AE manifolds in arbitrary dimension and without spin assumption \cite{BrW}; their spacetime extension \cite{BrW2} builds on the work of Schoen and Yau \cite{SY81}. For AE manifolds the theorem is therefore settled.

The situation changes completely when the end is only locally Euclidean or carries a compact factor.
\begin{itemize}[leftmargin=2em]
\item \emph{ALE ends.} The Eguchi--Hanson metric on $T^*S^2$ is Ricci flat with ALE end $\R^4/\Z_2$ and mass zero, so the rigidity statement fails \cite{EH}. LeBrun constructed scalar-flat K\"ahler metrics on the total spaces of $\mathcal O(-k)\to\C P^1$, $k\ge3$, which have \emph{negative} mass \cite{LeBrun}, disproving the generalized positive action conjecture; Hein and LeBrun later expressed the mass of scalar-flat K\"ahler ALE surfaces through $c_1$ and the K\"ahler class \cite{Hein}.
\item \emph{AF ends of Kaluza--Klein type}, asymptotic to $\R^3\times S^1$. Witten showed that the Kaluza--Klein vacuum is unstable, with zero-energy initial data on $\R^2\times S^2$ induced by an equatorial slice of the five-dimensional Euclidean Schwarzschild instanton \cite{Witten82}; Brill--Pfister \cite{BP} and Brill--Horowitz \cite{BH} exhibited data of negative total energy. The Euclidean Reissner--Nordstr\"om metrics on $\R^2\times S^2$ are complete, scalar flat, and have arbitrarily negative mass for a fixed circle length at infinity \cite{AKK,BH,Dai}.
\item \emph{ALF ends.} The charged Taub-bolt metrics on $\C P^2\setminus\{\mathrm{pt}\}$ are complete, scalar flat, ALF with cross-section $S^3$, and have negative mass for suitable parameters \cite{AKK}.
\end{itemize}
In the opposite direction, positivity has been proved under additional hypotheses: for spin ALE manifolds whose spin structure at infinity matches the flat one (Dahl \cite{Dahl}), for scalar-flat K\"ahler ALE surfaces in terms of topology (Hein--LeBrun \cite{Hein}), for spin AF$_0$ manifolds with a matching condition at infinity (Minerbe \cite{Minerbe}), for spaces asymptotic to $\R^k\times X$ with $X$ of special holonomy and $k\ge3$ (Dai \cite{Dai}), and in the AF setting in dimensions at most seven when the circle at infinity is homotopically nontrivial (Liu--Shi--Zhu \cite{LSZ}, Chen--Liu--Shi--Zhu \cite{CLSZ}) or the coordinate sphere is null-homologous (Khuri--Wang \cite{KW}).

Rather than excluding the negative-mass examples by extra hypotheses, Alaee, Khuri and Kunduri proved a mass inequality that applies to them \cite{AKK}. They work with toric ALE and ALF $4$-manifolds, that is, manifolds with an effective isometric $T^2$-action compatible with the asymptotic structure. The orbit space is a half-plane whose boundary is divided into axis rods, each labelled by the primitive vector of the circle that degenerates there; the finite rods correspond to totally geodesic $2$-spheres (bolts) generating the second homology. Toric symmetry reduces the Ricci flat equations to an axisymmetric harmonic map into the hyperbolic plane, and for every rod data set and asymptotic structure there is a unique toric gravitational instanton $g_o$, which in general has conical singularities along the bolts. Their main theorem gives a sharp lower bound for the mass of \(g\) in terms of the mass of the corresponding gravitational instanton \(g_o\) and the difference of their integrated logarithmic angle defects along the bolts, with equality precisely when \(g\) is isometric to \(g_o\). 

The author observed that the negative mass of the Reissner--Nordstr\"om metrics has a spinorial explanation \cite[Section~5]{Dai}: the circle at infinity of $\R^2\times S^2$ bounds a disc, so the spin structure it inherits from the interior is the bounding one, which carries no parallel spinor, while Witten's argument needs a spinor asymptotic to a parallel one. All the positivity results above that use spinors assume, in one form or another, that the spin structure of the interior restricts at infinity to one that admits parallel spinors.

The goal of this paper is to understand negative mass from this point of view, and to compare the resulting picture with that of Alaee, Khuri and Kunduri. When the spin structure at infinity that carries parallel spinors does not extend over the interior, it still extends over the complement of a codimension-two locus $\Sigma$, and Witten's argument can be adapted for spinors that are allowed to be singular along $\Sigma$. The questions are then: where must $\Sigma$ lie, which singularities do harmonic spinors develop along it, and how does the singularity enter the mass identity.

We work in general dimension where possible and specialize to toric $4$-manifolds, where everything is explicit.
Let $\Sigma\subset M^m$ be compact and fix a spin structure $\sigma$ on
$X=M\setminus\Sigma$. Suppose the end of $M$ is asymptotic to a metric
$\bar b$ admitting a nonzero parallel spinor
$\psi_0$ in the induced spin structure. Identify spinors by the symmetric
gauge and cut off $\psi_0$ in the interior. Denote the resulting spinor
by $\ps$. We define the Dirac capacity form by
\begin{equation}\label{defintro}
	\Dcap_\sigma(\Sigma,\psi_0)
	:=\inf_{u\in\Cc(X;S_\sigma)}\nm{D(\ps+u)}_2^2.
\end{equation}
This is a nonnegative quadratic form on the space $\Pp$ of parallel
spinors on the model end. Its smallest eigenvalue with respect to
the pointwise inner product is
\[
\Dcap_\sigma(\Sigma)
:=\min_{\psi_0\in\Pp,\,|\psi_0|=1}\Dcap_\sigma(\Sigma,\psi_0).
\]
The choice of $\sigma$ matters even when $M$ itself is spin.
Following Alaee--Khuri--Kunduri \cite{AKK}, we normalize the mass
as $1/(4\pi)$ times the metric flux. Thus $\mathfrak m$ and
$\Dcap_\sigma(\Sigma)$ have the same scaling.

\begin{theorem}[Mass and capacity]\label{main}
	Assume the end and regularity conditions of Section~\ref{cap} and
	$R_g\ge0$ on $X$. Let $\Pi$ project orthogonally onto the
	distributional $L^2$ kernel $\K$ of $D$. Then
	\begin{align}
		\Dcap_\sigma(\Sigma,\psi_0)&=\nm{\Pi D\ps}_2^2
		=\sup_{0\ne\eta\in\K}
		\frac{|\ip{D\ps}{\eta}_{L^2}|^2}{\nm{\eta}_2^2},\label{thomson}\\
		\pi\Mref(g)|\psi_0|^2&\geq-\frac{m-1}{m}\Dcap_\sigma(\Sigma,\psi_0).\label{mainineq}
	\end{align}
	The supremum is zero if $\K=0$. Choosing a unit spinor of least capacity gives
	\[
	\pi\Mref(g)\geq-\frac{m-1}{m}\Dcap_\sigma(\Sigma).
	\]
	The coefficient is optimal for each $m\geq4$, even for smooth scalar-flat
	metrics on $\R^2\times S^{m-2}$ asymptotic to $\R^{m-1}\times S^1$.
\end{theorem}

The coefficient comes from splitting $\nabla\phi$ into its Clifford
trace and its twistor part. To study equality we assume the end is
nonparabolic in the sense of \eqref{endenergy}. This holds for all
the models in Section~\ref{models}. Proposition~\ref{minimizer} gives
a unique minimizer $\Phi$ in the prescribed affine energy space.
It satisfies $D\Phi=\Pi D\ps$, and the exact remainder in
\eqref{mainineq} is
\[
\nm{\tw\Phi}_2^2+\tfrac14\int_X R_g|\Phi|^2\dv ,
\qquad \tw_Z\Phi=\nabla_Z\Phi+\tfrac1m\Cl(Z)D\Phi .
\]
The minimizer, its Dirac derivative and a harmonic spinor tending
to $\psi_0$ thus play different roles. In particular a harmonic spinor
with a nonzero singular trace is excluded from the competition in
\eqref{defintro}.

\begin{theorem}[Rigidity]\label{rigid}
	Assume the hypotheses of Theorem~\ref{main} with $m\ge3$ and a
	nonparabolic end. For a unit parallel datum $\psi_0$, equality holds
	in \eqref{mainineq} if and only if $R_g=0$ on $X$ and the minimizer
	$\Phi$ is a twistor spinor. In that case the zeros of $\Phi$ are
	isolated. On their complement the metric $h=|\Phi|^{-4}g$ is
	Ricci-flat and
	\begin{equation}\label{conformalrigidity}
		\nabla^h\bigl(|\Phi|^{-1}\Phi\bigr)=0,\qquad
		g=U^{4/(m-2)}h,\qquad \Delta_h U=0,\qquad U=|\Phi|^{m-2}\le1 .
	\end{equation}
	At equality, zero mass forces $\Phi$ to be parallel, while negative
	mass forces $|\Phi|<1$ everywhere on $X$. If $g$ is smooth across
	a smooth codimension-two patch of $\Sigma$ where $\sigma$ is twisted,
	then
	\[
	\pi\Mref(g)>-\frac{m-1}{m}\Dcap_\sigma(\Sigma).
	\]
\end{theorem}

A twist means that the spin structure on a punctured normal disc
does not extend across its center. Theorem~\ref{sharp} constructs
a sequence of smooth metrics with one twisted bolt for which the
ratio $-\pi\Mref(g)/\Dcap_\sigma(\Sigma)$ tends to $(m-1)/m$.
Proposition~\ref{conerigidity} gives the same
strictness for twisted conical collars of angle less than $4\pi$.
If the metric is allowed to degenerate at $\Sigma$, equality can
occur with negative mass, as Proposition~\ref{singularextremizer} shows.

\subsection{Why a capacity is needed}
For a smooth sphere on which the circle collapses, called a \emph{bolt},
the classical scalar capacity is zero. In a polar spin frame the periodic
angular mode admits a harmonic term of order $s^{-1/2}$ at distance $s$
from the bolt. This term is locally square integrable and can pair
nontrivially with the data at infinity. Its ordinary Dirichlet energy
diverges. Formula \eqref{thomson} detects precisely the part of the
$L^2$ kernel carrying flux.

A bound in terms of bolt area alone would be particularly simple.
The Schwarzschild, Reissner--Nordstr\"om and charged Taub-bolt families
all satisfy $\Mref>-\area(B)$ in the conventions used here. Yet Horowitz
and Lu \cite{HLu} constructed scalar-flat metrics of arbitrarily negative
mass at fixed bolt area and fixed asymptotic circle length. In
Section~\ref{radial} we deduce that even the \emph{least} capacity
eigenvalue is unbounded under these two constraints. We give a separate
construction to test the optimal coefficient in \eqref{mainineq}.
For a spherical quotient the capacity reduces to a one-dimensional
integral, which makes it possible to compute both sides of the inequality
along the construction.

\subsection{Which bolts contribute?}
On a toric four-manifold a spin structure on the principal orbits
determines a parity character $\eps$ on the torus lattice. A rod with
primitive vector $v$ is twisted precisely when $\eps(v)=0$.
Adjacent rods form a lattice basis, so twisted bolts are disjoint once
the end axes are filled in. A second condition comes from analysis.
If a parallel spinor has torus weight $w$, a twisted bolt can carry its
singular trace only if $w(v)=0$. This is an equality of weights, stronger
than the parity condition.

\pagebreak[3]
\begin{theorem}[Weight criterion for nonnegative mass]\label{weightintro}
	Consider a smooth toric four-manifold with the orbit structure
	of Section~\ref{topology}, nonnegative integrable scalar curvature and
	one of the following equivariantly identified ends at the rates of
	Section~\ref{cap}. Assume an admissible parallel spinor of weight $w$
	exists. If $w(v)\ne0$ on every finite rod, then
	\[
	\M_b(g)\ \geq\
	\begin{cases}
		0 &\text{on an ALE or an untwisted product $\mathrm{AF}_0$ end},\\
		k\pi\ell^2 &\text{on an $\mathrm{ALF}$ end with the degree-$k$
			circle model of \eqref{gh}.}
	\end{cases}
	\]
	The capacity of that spinor is zero. The conclusion also holds for
	the disjoint conical collars of Section~\ref{collar} with cone angles
	strictly less than $4\pi$ along the twisted bolts, provided the other
	rods are smooth. In either case the mass inequality is strict if
	there is a twisted bolt.
\end{theorem}

For example, in the product case $w(a,b)=\pm a/2$. A finite rod
$(2,1)$ obstructs extension of the periodic spin structure but carries
no trace in either of these weights. Only the rods parallel to the
asymptotic circle can contribute. Theorem~\ref{weightintro} follows from
a local estimate for the nonzero angular modes and a global vanishing
argument in Corollary~\ref{weightcor}, together with
Theorem~\ref{rigid} and Proposition~\ref{conerigidity} for strictness.

\subsection{Organization}

Sections~\ref{cap} and \ref{radial} prove the inequality and sharpness
without a boundary regularity theorem. Section~\ref{rigidity} treats
equality and constructs a singular extremizer. Section~\ref{topology} determines
the spin structures and reference masses. Section~\ref{weighted}
constructs maximal-domain solutions by duality. Section~\ref{boundary}
identifies the boundary data and treats both spectral and local conditions.
Section~\ref{energy} computes the finite parts. Section~\ref{comparison}
compares these results with the rod comparison of \cite{AKK}.

\subsection{AI disclosure statement}
The author used Claude ([Opus 5.5]) and ChatGPT ([Astra 6.2, 6.3]) to help prepare this paper. They assisted with literature searches, drafting and restructuring the exposition, carrying out and checking computations, proposing arguments for several of the statements, and typesetting in LaTeX. The research questions, the guiding viewpoint, and the overall direction of the work are the author's. The author gratefully acknowledges Anthroupic and OpenAI for providing complimentary access through its Team plan for scientists and ChatGPT for Academic Researchers program. All mathematical content has been reviewed by the author, who takes full responsibility for the results, the proofs and any errors.

\section{The variational mass inequality}\label{cap}

\begin{setting}
	Let $M^m$ be connected and oriented, without boundary, with one end.
	Let $X=M\setminus\Sigma$ be connected and spin for a chosen structure
	$\sigma$, where $\Sigma$ is compact. The metric is smooth on $X$.
	In a fixed identification of the end with $(r_*,\infty)\times Y$,
	$Y$ closed, let $S_r$ denote a coordinate slice. Assume
	\begin{equation}\label{growth}
		\area_{\bar b}(S_r)=O(r^{n-1}),\qquad
		\vol_{\bar b}\{R<r<2R\}=O(R^n),\qquad
		|\dd r|_{\bar b}=O(1),\qquad n\geq3 .
	\end{equation}
	Here $n$ is the effective dimension and $m$ is the dimension of $M$.
	The connected model end carries a nonzero parallel spinor in the
	induced structure. With $e=g-\bar b$ in this chart, require
	\begin{equation}\label{decay}
		|e|_{\bar b}+r|\bar\nabla e|_{\bar b}=O(r^{-\tau}),
		\qquad \tau>(n-2)/2,\qquad R_g\in L^1\ \text{on the end}.
	\end{equation}
	The mass inequality additionally assumes $R_g\ge0$ on $X$.
\end{setting}

No regularity at $\Sigma$ enters the variational inequality. Typically
$\Sigma$ is a finite union of closed codimension-two submanifolds and
the metric completion fills them in. Our annular volume assumption
is stated separately since an upper bound on slice areas alone gives
no bound on the radial lapse.

We use the complex spinor bundle, with inner product linear in the
first entry. Clifford multiplication $\Cl(v)$ is skew-adjoint and
$\Cl(v)^2=-|v|^2$. We identify vectors and covectors by the metric
in use. Write $D=\sum_j\Cl(e_j)\nabla_{e_j}$ and use real parts in
quadratic identities. For a model $b$, write $h=g-b$ and define
\begin{equation}\label{mass}
	\M_b(g)=\frac1{4\pi}\lim_{r\to\infty}
	\int_{S_r}\bigl(\dive_b h-\dd\tr_b h\bigr)(\nu_b)\,\dd A_b .
\end{equation}
Here $(\dive_b h)_i=(\nabla^b)^j h_{ji}$ and $\nu_b$ is the outward
$b$-unit normal to $S_r$.
For a product $\R^n\times Y_0$ this is
$\omega_{n-1}\vol(Y_0)/\pi$ times Dai's mass \cite{Dai},
where $\omega_j=|S^j|$ is the volume of the unit round sphere.
We keep the end identification fixed unless a change is explicitly
specified.

\subsection{The boundary calculation}
The positive endomorphism $(\bar b^{-1}g)^{-1/2}$ takes orthonormal
$\bar b$-frames to orthonormal $g$-frames. The path from the identity
defines the symmetric spin identification. Let $\phi_0$ be the
image of a model parallel spinor. Choose $\ps$ equal to $\phi_0$ outside
a compact set and zero on a neighborhood of $\Sigma$.

\begin{lemma}[Flux in the symmetric gauge]\label{flux}
	The mass $\Mref(g)$ exists. For $\phi=\ps+u$, $u\in\Cc(X;S_\sigma)$,
	\begin{equation}\label{exact}
		\pi\Mref(g)|\psi_0|^2
		=\int_X \bigl(|\nabla\phi|^2+\tfrac14R_g|\phi|^2-|D\phi|^2\bigr)\dv .
	\end{equation}
	Only the first derivatives in \eqref{decay} are needed.
\end{lemma}
\begin{proof}
	At a point of $S_r$ choose a $\bar b$-normal frame with $E_1=\nu_{\bar b}$
	there. In the image frame $e_a=E_a-\frac12 e_{aj}E_j+O(|e|^2)$
	we write $c_a=\Cl(e_a)$, using $e_{aj}$ for the components of the
	metric error. Koszul's formula gives
	\[
	\ip{\nabla_{e_a}e_j}{e_k}_g
	=\tfrac12(\bar\nabla_j e_{ak}-\bar\nabla_k e_{aj})
	+O(|e||\bar\nabla e|).
	\]
	Indeed, differentiating the frame correction cancels the
	$\bar\nabla_a e_{jk}/2$ in the variation of the Christoffel symbols.
	The background spin connection vanishes at this point and $\psi_0$
	is parallel. Consequently
	\[
	\nabla_{e_a}\phi_0
	=\tfrac18\sum_{j,k}(\bar\nabla_j e_{ak}-\bar\nabla_k e_{aj})
	c_jc_k\phi_0+O(|e||\bar\nabla e|)|\psi_0|.
	\]
	In $\nabla_{\nu_g}+\Cl(\nu_g)D$ the normal derivative cancels.
	Replacing $\nu_g$ by $e_1$ in the remaining expression costs
	$O(|e||\bar\nabla e|)$. The terms with four distinct indices in
	$\sum_{a>1}c_1c_a\nabla_{e_a}$ cancel by symmetry in $a,k$ after
	antisymmetrizing $j,k$. Products of two distinct Clifford matrices
	have imaginary expectation. The scalar products
	$c_1c_ac_ac_1=1$ and $c_1c_ac_1c_a=-1$ leave
	\[
	\tfrac14|\psi_0|^2\sum_{a>1}(\bar\nabla_a e_{a1}-\bar\nabla_1 e_{aa})
	=\tfrac14|\psi_0|^2\bigl(\dive_{\bar b} e-\dd\tr_{\bar b} e\bigr)(E_1).
	\]
	Changing the area measure has the same error order. Thus the integrated
	spinorial flux differs from one quarter of the metric flux times
	$|\psi_0|^2$ by $O(r^{n-2-2\tau})=o(1)$.
	
	The Schr\"odinger--Lichnerowicz formula on a truncation, integrated
	by parts, gives the integral in \eqref{exact} over that truncation as
	$\int_{S_r}\rip{(\nabla_{\nu_g}+\Cl(\nu_g)D)\phi}{\phi}\,\dd A_g$.
	There is no inner term. The squared derivative integral on a dyadic
	annulus is $O(R^{n-2-2\tau})$, and the scalar curvature term converges
	absolutely. Taking a nonzero datum first proves convergence of the metric
	flux. The same calculation gives \eqref{exact} for all data.
\end{proof}

\subsection{Projection and the exact remainder}
The space $\Pp$ is finite-dimensional since a parallel spinor is
determined by its value at one point. For $\psi_0\in\Pp$ put
$F_{\psi_0}=D\ps\in L^2$ and set
\[
\K=\{\eta\in L^2(X;S_\sigma):D\eta=0\text{ in distributions on }X\}.
\]
Test sections for distributional equations on $X$ are supported away
from $\Sigma$. In particular there is no prescribed trace in $\K$.

\begin{proof}[Proof of the inequality in Theorem~\ref{main}]
	Since $D$ is formally self-adjoint, $\K=(D\Cc(X;S_\sigma))^\perp$. The squared distance of $-F_{\psi_0}$
	from the closure of $D\Cc$ is exactly $\nm{\Pi F_{\psi_0}}_2^2$.
	Cauchy--Schwarz on $\K$ gives the supremum in \eqref{thomson}, attained
	by $\Pi F_{\psi_0}$ when it is nonzero. Changing the cutoff adds
	an element of $D\Cc$ to $F_{\psi_0}$. Thus $\psi_0\mapsto\Pi F_{\psi_0}$
	is well defined and linear on $\Pp$. The Hermitian form associated
	with $\Dcap_\sigma(\Sigma,\cdot)$ is
	\[
	(\psi_0,\psi'_0)\longmapsto
	\ip{\Pi F_{\psi_0}}{\Pi F_{\psi'_0}}_{L^2}.
	\]
	For any section $\phi$ put
	$\tw_Z\phi=\nabla_Z\phi+m^{-1}\Cl(Z)D\phi$.
	Orthogonal projection onto the kernel of Clifford contraction gives
	$|\nabla\phi|^2=|\tw\phi|^2+m^{-1}|D\phi|^2$. With
	$\alpha_m=(m-1)/m$, \eqref{exact} becomes
	\begin{equation}\label{twistorid}
		\pi\Mref(g)|\psi_0|^2+\alpha_m\nm{D\phi}_2^2
		=\nm{\tw\phi}_2^2+\tfrac14\int_X R_g|\phi|^2\dv .
	\end{equation}
	Since the right hand side is nonnegative, taking the infimum over
	$\phi\in\ps+\Cc(X;S_\sigma)$ gives \eqref{mainineq}. The minus sign
	makes the lower bound strongest at a unit spinor realizing
	$\Dcap_\sigma(\Sigma)$. Section~\ref{sharpsec} proves optimality.
\end{proof}

If $\chi_R$ equals one up to radius $R$ and vanishes beyond $2R$, then
for $\eta\in\K$,
\begin{equation}\label{pair}
	\ip{F_{\psi_0}}{\eta}_{L^2}
	=-\lim_{R\to\infty}\ip{\Cl(\dd\chi_R)\ps}{\eta}_{L^2}.
\end{equation}
This follows by testing against $\chi_R\ps$. It identifies the numerator
in \eqref{thomson} with a flux at infinity. In the corresponding
Dirichlet problem for scalar capacity, $\nabla$ takes the place of
$D$, and the dual fields are divergence free off the compact set.
In either problem a trial extension gives an upper bound on capacity.
A trial dual field gives a lower bound. Only the first gives a lower
bound on mass directly from \eqref{mainineq}.

\subsection{Minimization in the energy completion}\label{energyspace}

Fix $R_0$ large enough that $\ps$ agrees with the image of $\psi_0$
on $E=\{r>R_0\}$. We call the end \emph{nonparabolic} if
\begin{equation}\label{endenergy}
	e_\infty:=\inf_v\int_E|\dd v|^2\dv>0 ,
\end{equation}
where $v$ ranges over real locally Lipschitz functions vanishing near
$R_0$ and equal to one for all sufficiently large $r$. The sign of
$e_\infty$ is independent of $R_0$. Indeed, a sequence with energy
tending to zero converges to zero in $L^2$ on each bounded annulus
starting at $R_0$, by the zero inner trace and Poincar\'e's inequality.
Multiplying by a fixed cutoff then moves the inner boundary outwards.
Extension by zero moves it inwards.

\begin{prop}[Energy minimizer]\label{minimizer}
	Suppose $R_g\ge0$. If $e_\infty=0$, then $\Mref(g)=0$ and
	$\Dcap_\sigma(\Sigma,\cdot)\equiv0$. If $e_\infty>0$, the completion $\HH$ of
	$\Cc(X;S_\sigma)$ in the norm $\nm{Du}_2$ embeds continuously in
	$H^1_{\rm loc}(X;S_\sigma)$. There is a unique minimizer
	$\Phi\in\ps+\HH$ of \eqref{defintro}. It is smooth on $X$ and satisfies
	\begin{align}
		D\Phi&=\Pi F_{\psi_0},\qquad D^2\Phi=0\quad\text{on }X,\label{minpde}\\
		\pi\Mref(g)|\psi_0|^2+\alpha_m \Dcap_\sigma(\Sigma,\psi_0)
		&=\nm{\tw\Phi}_2^2+\tfrac14\int_X R_g|\Phi|^2\dv .\label{remainder}
	\end{align}
	For $|\psi_0|=1$ one has $|\Phi|\le1$, and if $\Phi$ is parallel
	then $|\Phi|\equiv1$. Thus $\Phi\not\equiv0$ for nonzero data.
\end{prop}
\begin{proof}
	By homogeneity take $|\psi_0|=1$. If $e_\infty=0$, choose $0\le v_j\le1$
	with energy tending to zero and pass to a subsequence converging to zero
	almost everywhere on $E$. Extend $v_j\ps$ by zero to the interior.
	These are admissible by smoothing the correction on compact subsets
	of $X$. The product rule and dominated convergence give
	\[
	\nm{D(v_j\ps)}_2+\nm{\nabla(v_j\ps)}_2+
	\nm{R_g^{1/2}v_j\ps}_2\longrightarrow0 ,
	\]
	since all three corresponding norms of $\ps$ are finite by
	Lemma~\ref{flux}. Now use \eqref{defintro} and \eqref{exact}.
	
	Suppose $e_\infty>0$. Fix a smooth cutoff $\theta$ on $E$, zero near
	$R_0$ and one beyond a bounded connected annulus $A\Subset E$
	containing its transition. For $w\in\Cc(X)$ let $a$ be its average
	over $A$. If $a\ne0$, test \eqref{endenergy} with $\theta(1-w/a)$.
	Poincar\'e's inequality gives
	\[
	e_\infty^{1/2}|a|\le \nm{\dd w}_{L^2(E)}
	+\nm{\dd\theta}_\infty\nm{w-a}_{L^2(A)}
	\le C\nm{\dd w}_2 .
	\]
	This bound also holds for $a=0$. Applying Poincar\'e's inequality
	with the same average on a connected relatively compact domain
	containing $A$ and a given compact $K\subset X$, we obtain
	\begin{equation}\label{localcoercive}
		\nm{w}_{L^2(K)}\le C_K\nm{\dd w}_2 .
	\end{equation}
	The estimate extends to compactly supported Lipschitz functions.
	Apply it to $|u|$ and use Kato's inequality and the identity
	\[
	\nm{Du}_2^2=\nm{\nabla u}_2^2+\tfrac14\nm{R_g^{1/2}u}_2^2,
	\qquad u\in\Cc(X;S_\sigma).
	\]
	This realizes the completion by local $H^1$ sections. The realization
	is injective since the $L^2$ limit of $Du$ is the distributional
	Dirac derivative of the local limit. Thus $D$ maps $\HH$ isometrically
	onto $\overline{D\Cc}$. Choose $u_*\in\HH$ with
	$Du_*=-(1-\Pi)F_{\psi_0}$. Projection gives the unique minimizer
	$\Phi=\ps+u_*$ and \eqref{minpde}. Interior elliptic regularity
	gives smoothness. Passing to the limit in \eqref{twistorid} gives
	\eqref{remainder}.
	
	To prove the pointwise bound, take $\phi_j=\ps+u_j$ with
	$u_j\in\Cc(X;S_\sigma)$ tending to $u_*$ in $\HH$. Project $\phi_j$
	onto the closed unit ball in each fiber, obtaining $P\phi_j$.
	The difference is compactly supported in $X$, so $P\phi_j$ is
	admissible by local $H^1$ approximation. Where $r_j=|\phi_j|>1$,
	write $\phi_j=r_j\omega_j$ with $|\omega_j|=1$. Then
	\[
	|\nabla\phi_j|^2-|\nabla P\phi_j|^2
	=|\dd r_j|^2+(r_j^2-1)|\nabla\omega_j|^2 .
	\]
	The fluxes in \eqref{exact} agree and the scalar term decreases under
	projection. Hence
	\[
	\nm{\dd(r_j-1)_+}_2^2
	\le \nm{D\phi_j}_2^2-\nm{D(P\phi_j)}_2^2
	\le \nm{D\phi_j}_2^2-\Dcap_\sigma(\Sigma,\psi_0)\longrightarrow0 .
	\]
	Apply \eqref{localcoercive} to $(r_j-1)_+$ and pass to the local
	$L^2$ limit to get $|\Phi|\le1$. Finally, if $\Phi$ is parallel of
	length $c<1$, then $\theta(r_j-c)/(1-c)$ is admissible in
	\eqref{endenergy}. Its energy tends to zero since $r_j\to c$ in
	$L^2(A)$ and $\nm{\nabla\phi_j}_2\to0$. This is a contradiction.
\end{proof}

\begin{remark}[Model ends and the Hardy estimate]\label{hardyverify}
	Nonparabolicity implies infinite volume. Indeed cutoffs rising from
	zero to one on $R<r<2R$ give
	$e_\infty\le CR^{-2}\vol_g\{R<r<2R\}$ by \eqref{growth}--\eqref{decay}.
	On the ends of Section~\ref{models} the measure is uniformly comparable
	to $r^{n-1}\dd r$ times a fixed link measure and
	$|\partial_r v|\le C|\dd v|$. Along each ray,
	\[
	1\le\left(\int_{R_0}^\infty |\partial_r v|^2r^{n-1}\,\dd r\right)
	\left(\int_{R_0}^\infty r^{1-n}\,\dd r\right)
	\]
	for the tests in \eqref{endenergy}. Integration over the link gives
	$e_\infty>0$ since $n>2$.
	
	For these ends and the uniformly comparable compact geometries of
	Section~\ref{weighted}, one also has, with $\rho\ge1$ smooth on $M$
	and equal to $r$ near infinity,
	\begin{equation}\label{hardyend}
		\nm{v/\rho}_2\le C\nm{\dd v}_2,\qquad v\in\Cc(X).
	\end{equation}
	Integrating $\partial_r(r^{n-2})|v|^2$ along each ray from a fixed
	large radius gives a favorable lower endpoint term. Cauchy--Schwarz
	bounds $\int|v|^2r^{n-3}\,\dd r$ by $4/(n-2)^2$ times
	$\int|\partial_rv|^2r^{n-1}\,\dd r$. Integrate over the link and
	apply Poincar\'e's inequality on the compact part, extending $v$ by
	zero near $\Sigma$ and controlling constants on an overlapping annulus.
	By Kato's inequality, $\HH$ then embeds in $\rho L^2$.
	
	Conversely, \eqref{hardyend} and $\int_E r^{-2}\dv=\infty$ suffice
	for nonparabolicity. Otherwise $\theta(1-v_j)$ for the sequence above
	would have bounded Dirichlet energy, whereas its weighted $L^2$ norm
	would diverge by Fatou's lemma.
\end{remark}

\subsection{Elementary properties}
For compact $K\supset\Sigma$ require the competitors to vanish near
$K$. This defines $\Dcap_\sigma(K,\psi_0)$ by the same infimum.
It increases under inclusion and satisfies
$\Dcap_\sigma(T_\delta,\psi_0)\downarrow \Dcap_\sigma(\Sigma,\psi_0)$ for shrinking
closed tubes about $\Sigma$, since every competitor vanishes on one
such tube. Simultaneous rescaling of $g$ and $\bar b$ by $\lambda^2$
multiplies the mass and capacity by $\lambda^{m-2}$. Under a conformal
change $g'=e^{2p}g$ supported in a compact set the Dirac covariance
formula gives
\[
\nm{D_{g'}(e^{-(m-1)p/2}\phi)}_{L^2(g')}^2
=\int_X e^{-p}|D_g\phi|^2\dv .
\]
We suppress the isometric spin identification here. Thus a compact
conformal change gives a weighted variational problem.

\begin{lemma}[Removable components]\label{removable}
	If the metric and spin structure extend smoothly across a compact
	embedded codimension-two component, locally every maximal-domain
	section is in the minimal domain there. If all components are removable,
	$M$ is smooth and complete of infinite volume and $R_g\ge0$, then
	$\K=0$, $\Dcap_\sigma(\Sigma,\cdot)\equiv0$ and $\Mref(g)\ge0$.
\end{lemma}
\begin{proof}
	In normal distance $s$ take cutoffs rising linearly in $\log s$ from
	zero at $\delta^2$ to one at $\delta$. Their squared gradient norms are
	$O(|\log\delta|^{-1})$. Testing the maximal equation against a smooth
	test spinor times the cutoff, the error is bounded by the product of
	the $L^2$ norm of the section, the $L^2$ norm of the cutoff derivative
	and the test spinor's supremum. Hence the equation extends weakly,
	and interior regularity gives $H^1_{\rm loc}$. Approximate localized
	sections first by smooth ones and then cut these off. Products of
	cutoffs handle a finite union of smooth components when the bundle
	extends across the union. Finally apply the compact Lichnerowicz
	identity to $\chi_R\eta$ for $\eta\in\K$, with $|\dd\chi_R|\le C/R$.
	The derivative norm tends to zero, so $\eta$ is parallel and vanishes
	by infinite volume.
\end{proof}

\section{Spherical quotients and the optimal constant}\label{radial}

\subsection{Static reduction}
Let $m=n+1$, $n\ge3$, and let $(N^n,h)$ be a spin asymptotically
Euclidean manifold with compact boundary $B$. Consider the completion of
\begin{equation}\label{static}
	g=h+f^2\,\dd\varphi^2,\qquad
	\varphi\in\R/2\pi\Z,\qquad f>0\ \text{on }N^\circ .
\end{equation}
At the boundary assume $h=\dd s^2+h_s$ with $h'_0=0$ and
$f=cs+O(s^3)$ in smooth collars, $c>0$. At infinity assume
\eqref{decay} relative to $b=g_{\rm eucl}+\ell^2\dd\varphi^2$,
$R_h\in L^1$ there, and
$f=\ell(1-\mu_f r^{2-n})+O_1(r^{2-n-\epsilon})$, $\epsilon>0$.
The subscript means that one derivative has the corresponding extra
power of decay. Let $m_N$ be the ADM mass of $h$ normalized by
$1/(2(n-1)\omega_{n-1})$. We take the spin structure periodic in
the circle frame. On invariant spinors use the restricted ambient
Clifford module over $N$ and denote its horizontal Dirac operator by $D_h$.

\begin{prop}[Mass, flux and reduction]\label{smarr}
	With $\Delta=\dive\nabla$ one has
	\begin{align}
		R_g&=R_h-2f^{-1}\Delta_h f,\qquad
		D_g(f^{-1/2}\chi)=f^{-1/2}D_h\chi, \label{diracstatic}\\
		\M_b(g)&=\ell\omega_{n-1}\big((n-1)m_N-(n-2)\mu_f\big)\label{staticmass}\\
		&= (n-1)\omega_{n-1}\ell m_N-\int_B c\da_h
		-\tfrac12\int_N (R_h-R_g)f\,\dd V_h .\label{smarrid}
	\end{align}
	The last integral can be taken as an exhaustion limit.
\end{prop}
\begin{proof}
	For $V=f^{-1}\partial_\varphi$ and horizontal lifts $Z$ one has
	$\nabla_ZV=0$, $\nabla_VZ=Z(\log f)V$ and
	$\nabla_VV=-\nabla^h\log f$. The mixed sectional curvatures are
	$-f^{-1}\nabla_h^2 f(Z,Z)$ for unit $Z$. The vertical spin derivative
	contributes $\frac12\Cl(\dd\log f)$ to the invariant Dirac operator,
	cancelled by differentiating $f^{-1/2}$. This proves \eqref{diracstatic}.
	In \eqref{mass} the horizontal flux is $2\pi\ell$ times the raw
	$n$-dimensional flux. The vertical perturbation has zero divergence
	and trace $f^2/\ell^2-1$, contributing
	$-2(n-2)\mu_f r^{1-n}+o(r^{1-n})$ to the radial integrand. This proves
	\eqref{staticmass}. Integrating $\Delta_h f$ gives the two outward
	fluxes $(n-2)\omega_{n-1}\ell\mu_f$ and $-\int_B c\da_h$.
	Substitution gives \eqref{smarrid}.
\end{proof}

The coefficient of the bolt volume in \eqref{smarrid} is $-1$ for a
smooth collapse in every dimension. Neither of the remaining terms
has the sign needed to deduce an area inequality from $R_g\ge0$ alone.

\subsection{An exact capacity formula}
Suppose the quotient is conformally Euclidean on $t=|x|\ge a>0$,
\[
h=H(t)^2(\dd t^2+t^2g_{S^{n-1}}),\qquad H(a)>0,\qquad H(\infty)=1,
\]
where $H$ is smooth and positive, $f$ is radial and the preceding
hypotheses hold. Here $\Sigma$ is the bolt $B=\{t=a\}$.
Let $p$ be a constant spinor on the product end.

\begin{theorem}[Radial formula]\label{radcap}
	For all such metrics, with no scalar curvature sign assumption,
	\begin{equation}\label{caprad}
		I=\int_a^\infty H(t)t^{1-n}\dt,\qquad
		\Dcap_\sigma(B,p)=\frac{2\pi\ell\omega_{n-1}}{I}|p|^2 .
	\end{equation}
	In particular the only dependence on the circle function is through
	its value at infinity. The extremal field is
	\begin{equation}\label{extremal}
		\Pi F_p=\frac{\sqrt\ell}{I}\,
		f^{-1/2}H^{-(n-1)/2}t^{1-n}\Cl_0(\dd t)p .
	\end{equation}
	Here $\Cl_0$ denotes Euclidean Clifford multiplication in the conformal
	identification. Every unit datum realizes the smallest eigenvalue
	$\Dcap_\sigma(B)=2\pi\ell\omega_{n-1}/I$.
\end{theorem}
\begin{proof}
	For any spinor $q$ in the Euclidean module, \eqref{diracstatic} and
	conformal covariance give
	\[
	D_g(f^{-1/2}H^{-(n-1)/2}q)
	= f^{-1/2}H^{-(n+1)/2}D_0q .
	\]
	Set $L(t)=I^{-1}\int_a^t H(y)y^{1-n}\,\dd y$ and
	$\Phi=f^{-1/2}H^{-(n-1)/2}\sqrt\ell\, L(t)p$.
	Its Dirac derivative is the right hand side of \eqref{extremal}.
	Since $t^{1-n}\Cl_0(\dd t)p$ is the Clifford gradient of
	$t^{2-n}/(2-n)$ applied to a constant spinor, it is Euclidean harmonic
	for $D_0$. Thus $D_g\Phi\in\K$, with squared norm
	\[
	\frac{2\pi\ell\omega_{n-1}}{I^2}|p|^2
	\int_a^\infty H(t)t^{1-n}\dt .
	\]
	It remains to check that this derivative belongs to the correct affine
	space. Near $a$, $\Phi=O((t-a)^{1/2})$ since $f$ has a simple zero.
	A cutoff on a layer of width $\delta$ costs $O(\delta)$ in squared
	Dirac norm, using $\dd V_g=O(t-a)\dt\,\dd\varphi\,\dd A_{S^{n-1}}$
	there. At infinity $\Phi-\widetilde p=O(t^{-\beta})$ with
	$\beta=\min\{n-2,\tau\}>(n-2)/2$, since the radial frame is the
	symmetric gauge. Cutting off this difference at $R$ costs
	$O(R^{n-2-2\beta})$ in squared norm in addition to the vanishing
	$L^2$ tail of its derivative. Hence $D\Phi-F_p\in\overline{D\Cc}$.
	Orthogonality proves \eqref{extremal} and \eqref{caprad}, including
	optimality against all nonradial and noninvariant competitors.
\end{proof}

\subsection{A smooth scalar-flat sequence}\label{sharpsec}
We construct metrics whose exterior is conformal to a flat product.
The conformal factor of the limiting exterior vanishes at the inner
sphere. A transition near this sphere makes the circle close smoothly
while preserving zero scalar curvature.

\begin{theorem}[Sharpness]\label{sharp}
	Fix $n\ge3$ and $\ell>0$. There are smooth complete scalar-flat metrics
	$g_\delta$ on $\R^2\times S^{n-1}$, with asymptotic circle length
	$2\pi\ell$ and a single bolt $B_\delta$, such that for every unit
	parallel datum $p$ in the periodic structure,
	\begin{equation}\label{limits}
		\lim_{\delta\downarrow0}
		\frac{-\pi\M_b(g_\delta)}{\Dcap_\sigma(B_\delta,p)}
		=\frac{n}{n+1},\qquad
		\lim_{\delta\downarrow0}
		\frac{\M_b(g_\delta)}{\vol_{g_\delta}(B_\delta)}=-\infty .
	\end{equation}
	In dimension four the bolt areas in this construction converge to a
	finite positive number.
\end{theorem}

\begin{proof}
	Write $d=n-2$, $\gamma=2/(n-1)$, $\lambda=2n/(n-1)$ and
	$k_0^2=(n-1)(n-2)/2$. For an inner radius $a$ to be fixed, set
	\[
	z=1-(a/t)^d,\qquad x=\log(t/a)=-d^{-1}\log(1-z).
	\]
	Thus $z$ ranges from zero to one and is harmonic in the Euclidean
	exterior. We use
	\begin{equation}\label{ansatz}
		g=U(z)^{4/(n-1)}
		\bigl(\dd t^2+t^2g_{S^{n-1}}+a^2 P(z)^2\dd\varphi^2\bigr).
	\end{equation}
	Primes in the next equations are $z$ derivatives. The metric in
	parentheses has scalar curvature $-2\Delta_0P/P$ and its Laplacian
	on $U$ is $P^{-1}\dive_0(P\nabla_0U)$. By the scalar curvature
	transformation law in dimension $n+1$, after division by the common
	factor $-2|\dd z|_0^2/P$, scalar flatness is equivalent to
	\begin{equation}\label{ode}
		\lambda(PU')'+P''U=0 .
	\end{equation}
	
	\smallskip\noindent\emph{The inner end.}
	Take near zero
	\[
	P_0(z)=e^x\frac{\sinh(k_0x)}{k_0},\qquad
	V_0(z)=e^{-(n-1)x/2}.
	\]
	With $P=P_0$ and $U=V_0$ the metric is
	\[
	a^2\left(\dd x^2+g_{S^{n-1}}+
	k_0^{-2}\sinh^2(k_0x)\dd\varphi^2\right).
	\]
	The curvature contributions $(n-1)(n-2)$ and $-2k_0^2$ cancel. The odd profile has derivative
	one at the origin, so the polar disc closes smoothly. In particular
	$V_0$ solves \eqref{ode} there, $V_0(0)=1$ and $P_0'(0)=1/d$.
	Multiplication of $V_0$ by any positive constant preserves these
	geometric properties.
	
	\smallskip\noindent\emph{The transition.}
	Choose a smooth nonincreasing $\zeta$ on $[0,\infty)$ equal to one
	on $[0,1]$ and zero on $[2,\infty)$. For $0<\delta<1/4$ put
	\[
	P_\delta(z)=\int_0^z P_0'(u)\zeta(u/\delta)\,\dd u,
	\qquad L_\delta=P_\delta(2\delta),\qquad a_\delta=\ell/L_\delta .
	\]
	Here $P_\delta$ is constant for $z\ge2\delta$. For small $\delta$,
	$P_\delta>0$ away from zero. Solve \eqref{ode} with $P=P_\delta$
	by setting $V_\delta=V_0$ up to $\delta$ and continuing by the ordinary
	differential equation. On $[2\delta,1]$, $V_\delta$ is affine.
	We claim that it is positive and that its exterior slope is
	asymptotic to $b_*/\delta$ for some $b_*>0$.
	
	Indeed, on $1\le y\le2$ the functions
	$p_\delta(y)=P_\delta(\delta y)/\delta$ converge in $C^2$ to
	$p_*(y)=d^{-1}\int_0^y\zeta(u)\,\dd u>0$. The rescaled solutions
	$W_\delta(y)=V_\delta(\delta y)$ solve
	$\lambda(p_\delta W_\delta')'+p_\delta''W_\delta=0$ in $y$,
	with data tending to $(1,0)$ at $y=1$. Continuous dependence gives
	$C^1$ convergence to the corresponding $W_*$. While $W_*>0$,
	\[
	\lambda p_*(y)W_*'(y)=
	\int_1^y(-p_*''(u))W_*(u)\,\dd u\ge0 .
	\]
	It follows that $W_*\ge1$ throughout. Since $\zeta$ drops from one
	to zero, $b_*=W_*'(2)>0$. This proves the claim, including positivity
	on the affine portion.
	
	\smallskip\noindent\emph{Normalization and limits.}
	Put $U_\delta=V_\delta/V_\delta(1)$ and $a=a_\delta$ in
	\eqref{ansatz}. Then
	\[
	L_\delta\sim\delta p_*(2),\qquad
	V_\delta(1)\sim b_*/\delta,\qquad
	U_\delta(z)=1-b_\delta(1-z)\quad(z\ge2\delta),
	\qquad b_\delta\longrightarrow1 .
	\]
	The last assertion follows by dividing the slope by $V_\delta(1)$.
	On $[0,2\delta]$ the normalized functions are $O(\delta)$, so
	$U_\delta\to z$ uniformly. Each metric is smooth at the bolt and
	complete, with a product background of radius $\ell$ and decay $t^{-d}$.
	Its quotient factor is $H=U_\delta^\gamma$, and outside the transition
	$f=\ell U_\delta^\gamma$. In particular the exterior metric is
	$U_\delta^{2\gamma} b$. The leading perturbation is
	$-2\gamma b_\delta(a/t)^d b$. Since $\dive_b(qb)-\dd\tr_b(qb)=-n\,\dd q$
	in dimension $n+1$, \eqref{mass} and \eqref{caprad} give
	\begin{align}
		\M_b(g_\delta)&=-\ell\omega_{n-1}\,n\gamma d\,
		b_\delta a_\delta^d,\label{sharpmass}\\
		\Dcap_\sigma(B_\delta,p)&=
		\frac{2\pi\ell\omega_{n-1}d\,a_\delta^d}
		{\int_0^1 U_\delta(z)^\gamma\,\dd z}\qquad (|p|=1).\label{sharpcap}
	\end{align}
	Here $\dd z=d\,a_\delta^d t^{1-n}\dt$. The first ratio in
	\eqref{limits} tends to $n\gamma/(2(1+\gamma))=n/(n+1)$.
	Finally
	\[
	\vol(B_\delta)=\omega_{n-1} a_\delta^{n-1} V_\delta(1)^{-2}
	\sim \frac{\omega_{n-1}\ell^{n-1}}{p_*(2)^{n-1}b_*^2}
	\delta^{\,3-n}.
	\]
	Equation \eqref{sharpmass} has order $-\delta^{\,2-n}$, proving the
	second limit. This completes the proof of Theorem~\ref{main}.
\end{proof}

\subsection{Fixed area and fixed circle length in dimension four}
Horowitz and Lu \cite{HLu} proved unboundedness of the negative
energy in four dimensions with \emph{both} geometric quantities held
exactly fixed.
For clarity we spell out its translation into the present setting.

\begin{cor}[Failure of area control]\label{area}
	Given $A>0$ and $\ell>0$, there are smooth, complete, simply connected
	toric scalar-flat four-manifolds with an $\mathrm{AF}_0$ end of circle
	length $2\pi\ell$ and one twisted bolt $B$ of area $A$ for which
	\[
	\M_b\longrightarrow-\infty,\qquad
	\Dcap_\sigma(B)\longrightarrow+\infty .
	\]
	In particular neither $\M_b\ge -C\area(B)$ nor
	$\Dcap_\sigma(B,p)\le C\area(B)|p|^2$ holds with a universal finite $C$.
\end{cor}
\begin{proof}
	Use \cite[\S\S II--IV]{HLu} with $\rho_0=\sqrt{A/(4\pi)}$, $R=\ell$.
	Their metric has the form
	\[
	\frac{\dd\rho^2}{\alpha\beta}+\rho^2g_{S^2}
	+\ell^2\alpha\,\dd\varphi^2,\qquad
	\alpha=\frac{\rho-\rho_0}{\rho-\rho_0+D_0}\exp(-P_*/\rho)
	\]
	for fixed $D_0>0$ and $P_*\to\infty$. Their positive solution $\beta$
	of the scalar constraint satisfies
	$\beta(\rho_0)=4/(\ell^2\alpha'(\rho_0)^2)$. In the coordinate
	$\sqrt{\rho-\rho_0}$ the coefficients are smooth even functions after
	factoring out the squared radius in the angular term. The displayed
	initial value gives the smooth polar angle. The completion is
	$\R^2\times S^2$, with the two circle rotations giving rods
	$(1,0),(0,1),(1,0)$. The middle rod is twisted for the periodic
	structure. Their expansions at infinity give decay of order one.
	In their equation (1) the normalization of the same flux is
	$1/(16\pi\cdot2\pi\ell)$, so $\M_b=8\pi\ell E_{\rm ADM}$.
	Their energy tends to $-\infty$. Now \eqref{mainineq} yields
	$\Dcap_\sigma(B)\ge -(4\pi/3)\M_b$, proving the claim.
\end{proof}

\subsection{The Reissner--Nordstr\"om subfamily}\label{rn}
Write $U=1-2M_0/r+q/r^2$, $\mu=\sqrt{M_0^2-q}>0$,
$r_\pm=M_0\pm\mu$ and assume $r_+>0$. Consider
\[
g=U^{-1}\dd r^2+r^2g_{S^2}+\ell^2U\,\dd\varphi^2,
\qquad r>r_+,\qquad \ell=r_+^2/\mu .
\]
The last equality is the smoothness condition $\ell U'(r_+)/2=1$.
Here $R_h=2q/r^4$ and $\Delta_h f=qf/r^4$, so $R_g=0$.
Since $m_N=\mu_f=M_0$, \eqref{staticmass} gives
$\M_b=4\pi\ell M_0$. The change
$r=t+M_0+\mu^2/(4t)$ takes the bolt to $a=\mu/2$ and gives $H=r/t$.
Thus
\[
I=\int_{\mu/2}^\infty
\left(1+\frac{M_0}{t}+\frac{\mu^2}{4t^2}\right)\frac{\dd t}{t^2}
=\frac8{3\mu}+\frac{2M_0}{\mu^2}.
\]
Write $x=M_0/\mu>-1$ and $A=\area(B)=4\pi r_+^2$. Since every
unit datum has the same capacity, \eqref{caprad} and \eqref{mainineq} give
\begin{equation}\label{rnratio}
	\frac{\M_b}{A}=x,\qquad
	\frac{\Dcap_\sigma(B)}{\pi A}=\frac{3}{4+3x},\qquad
	x\ge -\frac{9}{4(4+3x)} .
\end{equation}
For Schwarzschild, $x=1$, the capacity is $3\pi A/7$.
The identity $\M_b+A=4\pi\ell r_+>0$ holds throughout this family.
The ratio $-\pi\M_b/\Dcap_\sigma(B)=-x(4+3x)/3$ on $-1<x<0$
has maximum $4/9$ at $x=-2/3$, below the sharp coefficient $3/4$.
We compare the two mass bounds for this family in Section~\ref{sign}.

\section{Rigidity and the equality case}\label{rigidity}

The metrics of Theorem~\ref{sharp} approach the sharp coefficient as
the transition region shrinks in the $z$ coordinate. We now show why
each smooth metric in that family satisfies a strict inequality and
why the exterior profile $U(z)=z$ gives equality when degeneration at
$\Sigma$ is allowed.

Throughout this section assume the hypotheses of
Theorem~\ref{rigid}. Write $\Phi$ for the energy minimizer with unit
datum $\psi_0$. Equality in the bound involving $\Dcap_\sigma(\Sigma)$ holds
exactly when \eqref{mainineq} is an equality for some unit datum.
Indeed, the two nonnegative terms in
\[
\pi\Mref(g)+\alpha_m \Dcap_\sigma(\Sigma,\psi_0)
=\bigl(\pi\Mref(g)+\alpha_m\Dcap_\sigma(\Sigma)\bigr)
+\alpha_m\bigl(\Dcap_\sigma(\Sigma,\psi_0)-\Dcap_\sigma(\Sigma)\bigr)
\]
must then vanish separately. In the equality case every unit vector
in the least eigenspace gives equality in \eqref{mainineq}.

\subsection{From the twistor equation to a parallel spinor}

\begin{proof}[Proof of Theorem~\ref{rigid}]
	By \eqref{remainder}, equality implies $\tw\Phi=0$ and
	$R_g|\Phi|^2=0$. Set $\eta=D\Phi$. Then $D\eta=0$ and the twistor
	equation prolongs to the system
	\begin{equation}\label{prolong}
		\nabla_Z\Phi=-\frac1m\Cl(Z)\eta,\qquad
		\nabla_Z\eta=-\frac{m}{2(m-2)}\Cl(\Ric_g(Z))\Phi .
	\end{equation}
	Here $\Ric_g$ also denotes the Ricci endomorphism. In fact, with
	$R^S_{Z,W}=[\nabla_Z,\nabla_W]-\nabla_{[Z,W]}$, commute the first
	derivatives of $\Phi$ and contract in an orthonormal frame. The
	spin curvature identity and the Clifford relations give
	\[
	-\tfrac12\Cl(\Ric_g(Z))\Phi
	=\sum_i\Cl(e_i)R^S_{Z,e_i}\Phi
	=\tfrac{m-2}{m}\nabla_Z\eta-\tfrac1m\Cl(Z)D\eta .
	\]
	This proves the second equation. Thus $(\Phi,\eta)$ is parallel for
	a smooth connection on $S_\sigma\oplus S_\sigma$. The pair cannot
	vanish anywhere, since $X$ is connected and
	Proposition~\ref{minimizer} gives $\Phi\not\equiv0$. At a zero of
	$\Phi$ the map $Z\mapsto-\Cl(Z)\eta/m$ is injective, so the zero is
	isolated. By continuity $R_g=0$ on all of $X$. Conversely, $R_g=0$
	and $\tw\Phi=0$ imply equality by \eqref{remainder}.
	
	\smallskip\noindent\emph{The conformal factor.}
	We give the calculation behind the conformal criterion of
	Friedrich~\cite[Propositions 5--6]{Friedrich} to isolate the role of
	the end. Put $f=|\Phi|^2$ and $q=|\eta|^2$. Differentiating by
	\eqref{prolong} yields
	\begin{align*}
		\dd f(Z)&=\tfrac2m\rip{\Cl(Z)\Phi}{\eta},\\
		\nabla^2f&=\tfrac{2q}{m^2}g-\tfrac f{m-2}\Ric_g,\qquad
		\dd q=-\tfrac{m^2}{2(m-2)}\Ric_g(\nabla f,\cdot).
	\end{align*}
	In the Hessian formula we used
	$\rip{\Cl(Z)\xi}{\Cl(W)\xi}=g(Z,W)|\xi|^2$. It follows that
	\begin{equation}\label{twistorconstant}
		Q=fq-\tfrac{m^2}{4}|\dd f|^2
	\end{equation}
	is nonnegative and constant. Indeed the first identity bounds
	$|\dd f|$ by $2\sqrt{fq}/m$, and the other two give
	\[
	\dd Q=q\,\dd f+f\,\dd q-\tfrac{m^2}{2}\nabla^2 f(\nabla f,\cdot)=0 .
	\]
	Now $0\le Q\le q$ by Proposition~\ref{minimizer}. Since
	$\int_X q\dv=\Dcap_\sigma(\Sigma,\psi_0)<\infty$ and $X$ has infinite volume by
	Remark~\ref{hardyverify}, we conclude that $Q=0$.
	
	Where $f>0$, the vectors $\Cl(e_i)\Phi$ are orthogonal for the real
	inner product and have squared length $f$. The squared norm of the
	projection of $\eta$ onto their real span is
	$m^2|\dd f|^2/(4f)=q$. Hence
	\[
	\eta=\tfrac m{2f}\Cl(\dd f)\Phi,\qquad
	\nabla_Z\Phi=-\tfrac12\Cl(Z)\Cl(\dd\log f)\Phi .
	\]
	For $h=f^{-2}g$ the conformal connection formula, with the isometric
	identification of spinors understood, gives
	\[
	\nabla_Z^h(f^{-1/2}\Phi)=
	f^{-1/2}\bigl(\nabla_Z\Phi+\tfrac12\Cl(Z)\Cl(\dd\log f)\Phi\bigr)=0 .
	\]
	The spin curvature identity applied to this unit parallel spinor gives
	$\Ric_h=0$. Since $g=U^{4/(m-2)}h$ with $U=f^{(m-2)/2}$, the scalar
	curvature transformation law gives
	\[
	-\frac{4(m-1)}{m-2}\Delta_h U+R_h U
	=R_g U^{(m+2)/(m-2)}=0 .
	\]
	This proves \eqref{conformalrigidity}. Moreover, tracing the Hessian
	gives $\Delta_g f=2q/m$. If $f$ reaches one at any point, the strong
	maximum principle gives $f\equiv1$, so $\eta=0$ and $\Phi$ is parallel.
	At equality $\pi\Mref(g)=-\alpha_m\nm{\eta}_2^2$. Thus negative mass
	forces $f<1$ everywhere, whereas zero mass gives $\eta=0$ and hence
	$\nabla\Phi=0$ by \eqref{prolong}.
	
	\smallskip\noindent\emph{A smooth twisted patch.}
	Take a small normal disc at a smooth point of $\Sigma$ where $g$
	extends smoothly. In the spin structure extending over the disc, the
	connection in \eqref{prolong} has smooth coefficients. Its holonomy
	around a meridian of radius $s$ tends to the identity as $s\to0$.
	A twist tensors both summands by a flat sign line of holonomy $-1$.
	The holonomy in the twisted structure therefore tends to minus the
	identity and has no nonzero fixed vector for small $s$. This contradicts
	the existence of the parallel pair $(\Phi,\eta)$.
\end{proof}

\begin{cor}[Removable components]\label{removablerigidity}
	Suppose $M$ is smooth and complete, $\Sigma$ is a finite union of
	closed embedded codimension-two submanifolds, and $\sigma$ extends
	across their union. Then $\Dcap_\sigma(\Sigma,\cdot)\equiv0$ and equality in the optimized
	bound is equivalent to $\Mref(g)=0$. At equality every parallel
	datum on the reference end has a parallel representative on $M$
	in its prescribed energy class. In particular $g$ is Ricci-flat.
	If the end is asymptotically Euclidean, $(M,g)$ is Euclidean space.
\end{cor}
\begin{proof}
	Apply Lemma~\ref{removable}, using infinite volume. At zero mass,
	\eqref{minpde} and \eqref{remainder} give $D\Phi=0$ and $\tw\Phi=0$
	for every datum. Thus $\Phi$ is parallel. Its bounded norm gives
	local square integrability across $\Sigma$, so removability extends
	it smoothly over $M$. A nonzero parallel spinor implies Ricci flatness.
	In the asymptotically Euclidean case the volume ratio of geodesic balls
	tends to one at infinity. Bishop--Gromov comparison forces equality at
	every radius, hence the Euclidean conclusion.
\end{proof}

\subsection{Twisted conical collars}\label{conestrict}

The preceding holonomy argument uses smoothness of the prolonged
connection. For a conical metric we instead estimate the covariant
derivative of its second component.

\begin{prop}[Strictness at conical bolts]\label{conerigidity}
	Suppose $\Sigma$ consists of finitely many disjoint twisted bolts
	with the rotating collars of \eqref{coll}, and $0<c<2$ on every bolt.
	If $\Sigma\ne\varnothing$, then
	\[
	\pi\Mref(g)>-\frac{m-1}{m}\Dcap_\sigma(\Sigma).
	\]
\end{prop}
\begin{proof}
	Assume equality and take the pair in \eqref{prolong}. In each collar
	write $g=\dd s^2+h_s+F^2(\dd\varphi+\theta_s)^2$, using $F$ for the
	circle radius denoted by $f$ in \eqref{coll}. In particular
	$F=c(y)s+O(s^3)$. We first record the estimate $|\Ric_g|\le C/s$.
	For clarity, set $g_Q=\dd s^2+h_s$, $\Omega=\dd\theta$ on the quotient
	and $V=F^{-1}\partial_\varphi$. In a horizontal orthonormal frame
	the circle metric formulas give
	\begin{align*}
		(\Ric_g)_{ab}
		&=(\Ric_Q)_{ab}-F^{-1}(\nabla_Q^2F)_{ab}
		-\tfrac12 F^2\sum_j\Omega_{aj}\Omega_{bj},\\
		\Ric_g(V,V)&=-F^{-1}\Delta_Q F+\tfrac14 F^2\sum_{a,b}\Omega_{ab}^2,\\
		|\Ric_g(V,\cdot)|_{\rm hor}
		&\le C\bigl(|\dd F|\,|\Omega|+F|\nabla^Q\Omega|\bigr).
	\end{align*}
	These follow by Koszul's formula from the brackets in the proof of
	Lemma~\ref{reduced}. All quotient coefficients are smooth up to $s=0$,
	giving the claimed bound even when $c$ varies.
	
	Let $J=\Cl(\partial_s)$ and $K=\Cl(V)$. In an invariant spin frame the
	twisted frequencies are $\kappa\in\Z$. The vertical derivative computed
	in Lemma~\ref{reduced} is
	\[
	\nabla_V=\frac{i\kappa}{F}+\frac{\partial_s F}{2F}JK+O(1).
	\]
	Here $\dd_y\log F$ is bounded, and the remainder is bounded uniformly
	in $\kappa$. Since $JK$ has eigenvalues $\pm i$ and $\max c<2$,
	the quantities $|\kappa/c\pm1/2|$ have a uniform positive lower bound.
	The same holds for $s|\kappa\pm\partial_s F/2|/F$ at small $s$.
	Indeed the zero mode tends to $1/2$, while for $|\kappa|\ge1$ the
	numerator inside the absolute value is bounded below by
	$1-|\partial_s F|/2$. Parseval on each circle now gives
	\[
	\nm{\nabla_V\Phi}_{L^2(S^1)}
	\ge(\delta/s-C)\nm{\Phi}_{L^2(S^1)}
	\ge \tfrac{\delta}{2s}\nm{\Phi}_{L^2(S^1)}
	\]
	for some $\delta>0$ and all sufficiently small $s$. Integration and
	$\nabla\Phi\in L^2$ give $\Phi/s\in L^2$ near each bolt. By the Ricci
	estimate and \eqref{prolong}, $\nabla\eta\in L^2$ there as well.
	
	It follows that $\eta$ lies locally in the minimal Dirac domain.
	Indeed, after localization project onto the ball of radius $N$ in
	each fiber. The truncations converge in covariant $H^1$ by dominated
	convergence, since radial projection is a contraction and commutes
	with parallel transport. For fixed $N$, cut off on
	$\eps^2<s<\eps$ linearly in $\log s$. The squared derivative cost
	is $O(N^2/|\log\eps|)$ since the density is comparable to
	$s\ds\,\dd\varphi\,\dd A_{h_0}$. Smoothing off the bolts proves the
	assertion. Thus the compact Lichnerowicz inequality applies to
	$\chi_R\eta$, giving
	\[
	\nm{\nabla(\chi_R\eta)}_2\le\nm{D(\chi_R\eta)}_2
	=\nm{\Cl(\dd\chi_R)\eta}_2\le CR^{-1}\nm{\eta}_2 .
	\]
	Hence $\eta$ is parallel and vanishes by infinite volume. Then $\Phi$
	is a parallel spinor of unit length, contradicting $\Phi/s\in L^2$
	at any bolt.
\end{proof}

\subsection{Equality with negative mass}\label{negativeequality}

For $m=n+1\ge4$, take $M=\R^2\times S^{n-1}$ and
$\Sigma=\{0\}\times S^{n-1}$. On the complement use $t=a+|w|$,
where $w$ is the normal plane coordinate, and let $\varphi$ be its
polar angle of period $2\pi$. Choose the periodic spin structure in
the angular frame. For $a,\ell>0$ set
\begin{equation}\label{singularmodel}
	b=\dd t^2+t^2g_{S^{n-1}}+\ell^2\dd\varphi^2,\qquad
	U=1-(a/t)^{n-2},\qquad g=U^{4/(m-2)}b,\qquad t>a .
\end{equation}
The function $U$ is positive and $b$-harmonic, so $R_g=0$ on $X$.
The decay order $n-2$ satisfies \eqref{decay}. Both the circle length
and the diameter of the spherical factor tend to zero as $t\downarrow a$.
Thus \eqref{singularmodel} lies within the scope of Theorem~\ref{main}
but has no collar of the form \eqref{coll}.

\begin{prop}[A singular extremizer]\label{singularextremizer}
	Put $L=2\pi\ell\,\omega_{n-1}(n-2)a^{n-2}$. For each unit parallel
	spinor $p$ of $b$, the metric \eqref{singularmodel} satisfies
	\begin{equation}\label{singularvalues}
		\pi\M_b(g)=-\frac{m-1}{m-2}L,\qquad
		\Dcap_\sigma(\Sigma,p)=\frac m{m-2}L,\qquad
		\pi\M_b(g)=-\frac{m-1}{m}\Dcap_\sigma(\Sigma)<0 .
	\end{equation}
	The energy minimizer is $\Phi=U^{1/(m-2)}p$ in the conformal spin
	identification.
\end{prop}
\begin{proof}
	Since $\partial_t U=(n-2)a^{n-2}t^{1-n}$, the flux of $\dd U$
	through every slice $\{t=\mathrm{const.}\}$ in the metric $b$ is $L$.
	The conformal form of $g$ gives
	\[
	\dive_b(g-b)-\dd\tr_b(g-b)=-(m-1)\dd\bigl(U^{4/(m-2)}-1\bigr).
	\]
	Equation~\eqref{mass} gives the first identity in \eqref{singularvalues}. For the stated spinor
	the conformal Dirac formula
	gives
	\[
	D_g\Phi=\frac m{m-2}\,U^{-(m-1)/(m-2)}\Cl_b(\dd U)p.
	\]
	Because $D_b(\Cl_b(\dd U)p)=-(\Delta_b U)p=0$, a second application
	of conformal covariance gives $D_g^2\Phi=0$. Integrating over the
	level sets of $U$ yields
	\begin{align*}
		\nm{D_g\Phi}_2^2
		&=\left(\frac m{m-2}\right)^2
		\int_X U^{2/(m-2)}|\dd U|_b^2\,\dd V_b\\
		&=\left(\frac m{m-2}\right)^2 L\int_0^1 u^{2/(m-2)}\,\dd u
		=\frac m{m-2}L .
	\end{align*}
	
	We must also check $\Phi-\widetilde p\in\HH$ at both ends of $X$.
	Near $t=a$ write $x=t-a$, so $U$ is comparable to $x$.
	A cutoff rising from zero to one on $\eps<x<2\eps$ contributes
	at most
	\[
	C\eps^{-2}\int_\eps^{2\eps} x^{\,2(m-1)/(m-2)}\,\dd x
	=O(\eps^{m/(m-2)})
	\]
	to the squared commutator norm. Here the metric factors in the
	squared norm of the cutoff derivative and in the volume form combine
	to give $U^2$, and $|\Phi|^2=U^{2/(m-2)}$. At infinity
	$\Phi-\widetilde p=O(t^{2-n})$, so cutting off this correction on
	$R<t<2R$ costs $O(R^{2-n})$. The removed tails of
	$D_g(\Phi-\widetilde p)$ tend to zero in $L^2$. These approximations
	give the asserted membership. Since $D_g^2\Phi=0$, we have
	$D_g\Phi\perp D_g\Cc(X;S_\sigma)$. This proves minimality and
	\eqref{singularvalues}.
\end{proof}

Here $|\Phi|^{-4}g=b$ on all of $X$. In the variable
$z=1-(a/t)^{n-2}$ of \eqref{ansatz}, this example has $U(z)=z$
and $aP(z)=\ell$. The smooth sequence of Theorem~\ref{sharp}
approaches this profile in the normalized coordinate $z$ while
retaining a smooth bolt for each $\delta>0$.

\section{Spin structures, rods and reference metrics}\label{topology}

\subsection{The relative obstruction}
In this subsection cohomology has coefficients in $\F$. Let $M$ be
oriented and let $\Sigma=\bigsqcup_{i=1}^q\Sigma_i$ consist of compact
connected embedded submanifolds of codimension two. For a spin structure
$\sigma$ on $X=M\setminus\Sigma$, set $t_i=0$ if it extends across the
$i$th component and $t_i=1$ otherwise. In a frame extending over a normal
disc the lifted meridian closes for $t_i=0$. A polar frame rotates once,
so its lift closes for $t_i=1$. This reversal explains the periodic
singular mode. The definition makes no choice of normal orientation.

\begin{prop}[Twists with prescribed end data]\label{twist}
	Let $E$ be an exterior collar disjoint from $\Sigma$, equipped with a
	spin structure $\sigma_E$. A vector $t\in\F^q$ occurs for a spin
	structure on $X$ restricting to $\sigma_E$ if and only if
	\begin{equation}\label{relative}
		\sum_i t_i\,\PD_E[\Sigma_i]= w_2(TM,\sigma_E)
		\quad\text{in } H^2(M,E).
	\end{equation}
	Here $\PD_E$ is the image of the Thom class in relative cohomology.
	With the end identification of spin structures included, the set of
	solutions, when nonempty, is a torsor for $H^1(M,E)$. Without specified
	end data the same statement holds with $E=\varnothing$ and ordinary
	$w_2(TM)$.
\end{prop}
\begin{proof}
	The obstruction to lifting the oriented frame bundle through
	$\operatorname{Spin}(m)\to SO(m)$ relative to the given lift on $E$
	lies in $H^2(M,E)$. It is the only obstruction because the homotopy
	fiber of the corresponding map of classifying spaces is $K(\F,1)$
	\cite{LM}. Excision and the Thom isomorphism give
	$H^j(M,X)=H^{j-2}(\Sigma)$. The exact sequence of the triple contains
	\[
	0\longrightarrow H^1(M,E)\longrightarrow H^1(X,E)
	\xrightarrow{\partial}\F^q\xrightarrow{\iota}H^2(M,E)
	\longrightarrow H^2(X,E).
	\]
	The relative obstruction of a lift over $X$ evaluates to $t_i$ on
	each normal disc. Its image under $\iota$ is the prescribed class.
	Conversely \eqref{relative} kills the obstruction on $(X,E)$,
	so choose one lift with twist $t^0$. Twisting the lift by a class
	of $H^1(X,E)$ adds its meridional evaluations, namely its image by
	$\partial$. Since $t-t^0\in\ker\iota$, this gives every solution
	and identifies the ambiguity.
\end{proof}

For $M=\R^2\times S^2$ the ordinary class of the bolt in $H^2(M)$
is zero because the normal bundle is trivial. Its relative dual
evaluates to one on the disc ending at infinity. Thus the periodic
end structure requires the twist even though $w_2(TM)=0$.
On a spin manifold the change of spin structure can equivalently be
described by a flat real line bundle with holonomy $-1$ on the twisted
meridians. This description needs an initial global spin structure.

\begin{prop}[Codimension and representatives]\label{represent}
	Removal of a closed smooth submanifold of codimension at least three
	does not change spin structures or the fundamental group. For a finite
	transverse union of codimension-two submanifolds,
	Proposition~\ref{twist} holds with one bit per connected component
	of each smooth sheet. An integral lift of the relative obstruction
	in \eqref{relative} gives a compact smooth representative with oriented
	normal bundle when $E$ is the end of a compact core with boundary.
\end{prop}
\begin{proof}
	In codimension $k\ge3$ the relative groups in degrees one and two
	vanish by the Thom isomorphism. This gives the $H^1$ isomorphism and
	$H^2$ injection needed for the spin assertion. General position
	moves loops and their homotopies off the submanifold. At transverse
	crossings the intersections have codimension at least four. The
	relative groups supported on the intersections vanish through degree
	three by Thom and Mayer--Vietoris, giving the same direct sum in degree
	two as for disjoint sheets. Finally an integral relative class is the
	first Chern class of a complex line bundle trivialized on the end.
	Extend the unit section on a smaller end transversely across the core.
	Its zero set represents the required class.
\end{proof}

For the absolute class one can likewise use a real rank-two bundle
with $w_2$ equal to $w_2(TM)$, if available. Another construction
uses a generic map $\R^{m-1}\to TM$ of bundles. Its rank-drop locus
represents the mod-two dual of $w_2$ \cite{DS,MS}. The first two
rank-drop strata have codimensions $2$ and $6$, by the formula
$(m-r)(m-1-r)$ for rank $r$. Thus in dimensions at most five this
representative is smooth, possibly nonorientable. On an open manifold
this construction by itself supplies neither compactness nor the
relative condition \eqref{relative}. For a compact set of covering
dimension at most $m-3$, Alexander duality with \v Cech cohomology
and the universal coefficient theorem still give the cohomological
vanishing in degrees one and two. General position for the fundamental
group requires more regularity, as Antoine's necklace in $S^3$ illustrates.

\subsection{Toric four-manifolds}
Assume the orbit space is a half-plane, the principal part is the
product of its interior with $\T^2$, and there are no exceptional
orbits there. Let $\Lambda\simeq\Z^2$ be the period lattice in units
of $2\pi$. On the consecutive boundary intervals
$\Gamma_1,\ldots,\Gamma_{N+1}$ the collapsing circles are generated by
primitive $v_j\in\Lambda$ with $\det(v_j,v_{j+1})=\pm1$. The end
intervals are unbounded. Each finite interval lifts to a two-sphere
$B_j$, since the residual circle collapses at both ends. These are
the orbit hypotheses used below, as in \cite{AKK}.

\begin{prop}[Rod criterion]\label{rods}
	An invariant oriented frame of the principal part identifies spin
	structures there with $\eps\in\operatorname{Hom}(\Lambda,\F)$. The
	lift of the frame closes along $v$ precisely when $\eps(v)=0$.
	If $\eps(v_1)=\eps(v_{N+1})=1$, then
	\[
	S(\eps)=\{j:2\le j\le N,\ \eps(v_j)=0\},\qquad
	\Sigma_\eps=\bigsqcup_{j\in S(\eps)}B_j
	\]
	are the twisted indices and twisted set. The spin structure extends
	over $M\setminus\Sigma_\eps$ and across no component of $\Sigma_\eps$.
	For every finite $i$,
	\begin{equation}\label{parity}
		\sum_{j\in S(\eps)} B_j\cdot B_i\equiv B_i\cdot B_i\pmod2 .
	\end{equation}
\end{prop}
\begin{proof}
	The principal part retracts onto a torus, and the invariant frame
	fixes the zero character. Along a rod the polar frame makes one
	turn in the normal disc, so extension is equivalent to $\eps(v_j)=1$.
	At a corner the two adjacent generators rotate the two coordinate
	planes of $\C^2$. The lift extends over the corner if it extends over
	both axes. Since adjacent vectors form a basis and $\eps$ is nonzero,
	two adjacent evaluations cannot both vanish. Hence the indicated
	spheres are disjoint, and removing them leaves precisely the axes
	and corners across which the lift extends. Pairing the absolute
	form of \eqref{relative} with $B_i$ proves \eqref{parity} since
	$w_2(TM)[B_i]=B_i\cdot B_i\bmod2$ by splitting off $TB_i$.
\end{proof}

Equivalently write $v_{i+1}=\pm v_{i-1}+k_i v_i$. The normal disc
bundle of $B_i$ has clutching number $\pm k_i$ from the two corner
bases. With $t_j=1+\eps(v_j)$ the relation is
$t_{i-1}+t_{i+1}+k_i t_i=k_i$ in $\F$. The disjointness argument
uses dimension four. Two adjacent generators need not span the full
torus lattice in higher dimensions.

\subsection{Parallel spinors on the models}\label{models}
An \emph{admissible} character extends over the end axes and induces
a spin structure supporting a nonzero parallel spinor on the chosen
model. We use Ricci-flat cones $\dd r^2+r^2g_Y$ with closed link,
products $\R^n\times Y_0$ with compact Ricci-flat $Y_0$, and the
following four-dimensional models. The model is always restricted to
an exterior region. The effective dimension of a cone equals its
dimension, and that of a product is the Euclidean dimension.

\smallskip\noindent\emph{Flat product and screw ends.}
For $\R^3\times S^1_\ell$ let the first generator rotate $\R^3$
and the second translate the circle of length $2\pi\ell$. Smoothness
at the rotation axis and periodicity along the circle give
$\eps(1,0)=1$, $\eps(0,1)=0$. Parallel spinors have weights
$w(a,b)=\pm a/2$. If the translation includes a rotation by
$2\pi\beta\ell$, the lift has eigenvalues
$\pm e^{\pm i\pi\beta\ell}$, with a common choice of the outer sign.
No spinor is fixed when $\beta\ell\notin\Z$. An integral rotation can
be absorbed by changing the torus basis.

\smallskip\noindent\emph{ALE lens spaces.}
Use the convention in which the axes are $(0,1),(p,-q)$ and the
generator $(1,0)$ rotates the covering planes through
$(2\pi/p,2\pi q/p)$. The second generator makes a full turn in the
second plane. The half-spin representations give phases
$e^{\pm i\pi(1+q)/p}$ and $e^{\pm i\pi(1-q)/p}$. A choice of lift
multiplies both pairs by $(-1)^{\eps(1,0)}$.
Consequently an admissible lift exists exactly when $q\equiv\pm1\bmod p$.
For each choice of sign with $p\mid(1\pm q)$ the character has
$\eps(1,0)=(1\pm q)/p\bmod2$ and $\eps(0,1)=1$.
The $p$th power of that lift is the identity, since it lies over the
identity and fixes a nonzero spinor. For $p=2$ both lifts occur,
with opposite chiralities. In particular for the disk bundle
$\mathcal O(-k)$ the usual chain $(0,1),(1,0),(k,-1)$ has a twisted
middle rod for $k\ge3$, and admits an untwisted choice for $k=2$.

\smallskip\noindent\emph{Circle bundles of degree $k$.}
Fix $k\ge1$ and let $\eta$ be the length-normalized circle connection
on the degree-$k$ bundle over the exterior of a ball in $\R^3$,
so that $\int_{\rm fiber}\eta=2\pi\ell$. Up to orientation, take
\begin{equation}\label{gh}
	b=g_{\R^3}+\eta^2,\qquad
	\bar b=h g_{\R^3}+h^{-1}\eta^2,\qquad
	h=1+\frac{k\ell}{2r},\qquad \dd\eta=*_{3}\dd h .
\end{equation}
The first model is the constant-fiber model of \cite{AKK}, the
second is the Gibbons--Hawking metric \cite{GH}. The effective
dimension is three. The first model has nonzero vertical Ricci
curvature from the curvature of the circle connection. It cannot
carry a parallel spinor.

In the global coframe $h^{1/2}\dd x^i,h^{-1/2}\eta$ of $\bar b$ the
three forms $\eta\wedge\dd x^i-h\,\dd x^j\wedge\dd x^k$ for cyclic
$(i,j,k)$ are closed and form the parallel hyperk\"ahler triple.
Their constant components trivialize one half-spin connection in
the frame-defined spin lift. Along the fiber this coframe is invariant.
For axes $(1,0),(-1,k)$ with second generator the fiber, the character
is therefore $\eps(1,0)=1$, $\eps(0,1)=0$. When $k$ is even the other
end lift reverses the fiber sign. It cannot have parallel spinors in
the opposite chirality either, since parallel spinors of both
chiralities on the cover would force trivial restricted holonomy in
$\operatorname{Spin}(4)=SU(2)\times SU(2)$ and hence flatness.
For example, writing $\dd s=\sqrt h\,\dd r$ along a radial ray, the
radial--vertical sectional curvature is
$-(h^{-1/2})_{ss}/h^{-1/2}$, nonzero for large $r$ when $k\ell>0$.
Here the radial and fiber directions form a totally geodesic surface
since $\iota_{\partial_r}\dd\eta=0$.
This proves uniqueness of the admissible character for every $k$.
The single-center metric is used only at infinity.

The following table collects the characters in the displayed bases.
A pair $(e_1,e_2)$ in the middle column denotes the values of
$\eps$ on the two lattice generators. The last column lists twisted
finite rods, before any restriction to a spinor weight.
\begin{center}
	\small
	\begin{tabular}{@{}lll@{}}
		\toprule
		Geometry and ordered rods & $(e_1,e_2)$ & $S(\eps)$\\
		\midrule
		Product bubble \quad $(1,0),(0,1),(1,0)$ & $(1,0)$ & $\{2\}$\\
		Eguchi--Hanson \quad $(0,1),(1,0),(2,-1)$ & $(1,1)$ or $(0,1)$
		& $\varnothing$ or $\{2\}$\\
		LeBrun, $k\ge3$ \quad $(0,1),(1,0),(k,-1)$ & $(0,1)$ & $\{2\}$\\
		Taub--NUT \quad $(1,0),(-1,1)$ & $(1,0)$ & $\varnothing$\\
		Taub-bolt \quad $(1,0),(0,1),(-1,1)$ & $(1,0)$ & $\{2\}$\\
		\bottomrule
	\end{tabular}
\end{center}

\subsection{Changing the reference metric}\label{change}
We record the flux facts needed to compare the normalizations.
They do not require a parallel spinor.

\begin{prop}[Relative flux]\label{affine}
	Let $b$ obey \eqref{growth}, let $e=g-b=O_2(r^{-\tau})$ in
	$b$-covariant norms with $\tau>(n-2)/2$, and assume
	$R_b,R_g\in L^1$ on the end and
	$|\Ric_b|=O(r^{-2-\sigma_0})$ with $\sigma_0+\tau>n-2$.
	Then the limit \eqref{mass} exists and is unchanged by homologous
	exhausting cross sections escaping every compact set. If $b'-b$
	and $g-b'$ satisfy first-order decay with rates $\tau_1,\tau_2>0$
	summing to more than $n-2$, then whenever two of the three limits
	exist, so does the third, and
	\begin{equation}\label{changeid}
		\M_b(g)=\M_b(b')+\M_{b'}(g).
	\end{equation}
	The latter assertion only uses the slice-area estimate.
\end{prop}
\begin{proof}
	With $\nabla=\nabla^b$, the difference of the two Levi-Civita
	connections has components
	\[
	C^k_{ij}=\tfrac12 g^{kl}(\nabla_i e_{jl}+\nabla_j e_{il}-\nabla_l e_{ij}).
	\]
	Tracing the Ricci difference
	$\nabla_k C^k_{ij}-\nabla_j C^k_{ik}
	+C^k_{kl}C^l_{ij}-C^k_{jl}C^l_{ik}$ gives
	\[
	\dive_b\bigl(\dive_b e-\dd\tr_b e\bigr)
	=R_g-R_b+\ip{\Ric_b}{e}_b
	+O\bigl(|e||\nabla^2e|+|\nabla e|^2+|\Ric_b||e|^2\bigr).
	\]
	The two decay exponents $2+2\tau$ and $2+\sigma_0+\tau$ exceed $n$.
	Thus the divergence is integrable, and the divergence theorem gives
	the exhaustion claim. For \eqref{changeid} split $g-b$ linearly.
	Replacing $b$ by $b'$ in the flux density of $g-b'$ changes it by
	$O(r^{-1-\tau_1-\tau_2})$ including the change of unit normal and
	measure. This integrates to $o(1)$.
\end{proof}

Under these hypotheses an end-preserving model isometry leaves the
flux unchanged. So does a gauge perturbation $\mathcal L_Z b+q$ with
$|Z|=O(r^{1-\tau})$ and $|\nabla q|=o(r^{1-n})$, since
$\dive_b(\mathcal L_Z b)-\dd\tr_b(\mathcal L_Z b)
=\dive_b(\dd Z^\flat)+2\Ric_b(Z,\cdot)$.
By Stokes' theorem the first term on the right has zero flux through
a closed slice. The second contributes $O(r^{n-2-\tau-\sigma_0})$.
An assertion for arbitrary identifications requires a separate
description of the asymptotic coordinate changes of the model.

\begin{cor}[ALF normalization]\label{alf}
	For \eqref{gh} and $g-b=O_1(r^{-\tau})$, $\tau>1/2$, under the
	scalar and spin assumptions of Section~\ref{cap},
	\[
	\M_b(g)=k\pi\ell^2+\Mref(g),\qquad
	\M_b(g)\ge k\pi\ell^2-\frac{3}{4\pi}\Dcap_\sigma(\Sigma)
	\quad(R_g\ge0).
	\]
\end{cor}
\begin{proof}
	The effective rate relative to $\bar b$ is $\min\{\tau,1\}$.
	Write $u=h-1$, $v=h^{-1}-1$. Then
	$\bar b-b=ub+(v-u)\eta^2$. The $b$-unit vertical field is Killing,
	divergence free and geodesic, hence $\dive_b(q\eta^2)=0$ for basic $q$.
	Thus $\dive_b(\bar b-b)-\dd\tr_b(\bar b-b)=-2\dd u-\dd v$
	with radial component $k\ell/(2r^2)+O(r^{-3})$. Each slice has area $8\pi^2\ell r^2$.
	This gives $\M_b(\bar b)=k\pi\ell^2$, and \eqref{changeid} and
	Theorem~\ref{main} finish the proof.
\end{proof}

\section{Harmonic spinors with prescribed asymptotics}\label{weighted}

We now solve a different variational question. The requirement is
$D\psi=0$ on the complement, and the solution may have a singularity
excluded from \eqref{defintro}. Throughout this section assume
\eqref{growth}--\eqref{decay}, $R_g\ge0$, and that the compact part
of $M$ has a smooth background metric uniformly equivalent to $g$
off $\Sigma$. Let $\Sigma$ be a compact finite union of embedded
codimension-two submanifolds, allowing transverse crossings. At
infinity use one of the cone, product or Gibbons--Hawking models of
Section~\ref{models} with parallel data. The end estimates below also
give a sufficient hypothesis for other models.

\subsection{Weights and domains}
Extend $r$ to a smooth positive function $\rho\ge1$ on $M$.
We use
\[
\nm{v}_{L^2_\delta}=\nm{\rho^{-\delta-n/2}v}_2,\qquad
\nm{v}_{H^1_\delta}=\nm{v}_{L^2_\delta}
+\nm{\nabla v}_{L^2_{\delta-1}} .
\]
On a model end a pure power $r^p$ belongs to $L^2_\delta$ at infinity
precisely for $p<\delta$. Let $\Dom_{\min,\delta}$ be the graph closure
of $\Cc(X;S_\sigma)$ for $D:L^2_\delta\to L^2_{\delta-1}$, and let
$\Dom_{\max,\delta}$ be the space of $v\in L^2_\delta$ with
distributional $Dv\in L^2_{\delta-1}$. Denote the corresponding
operators by $\dsig$ and $\Dsig$. Put
\begin{equation}\label{interval}
	I_n=(1-n,0),\quad
	\delta^*=1-n-\delta,\quad \delta_c=(1-n)/2,\quad
	\delta_E=(2-n)/2 .
\end{equation}
The unweighted pairing identifies the dual of $L^2_\delta$ with
$L^2_{-n-\delta}$. In particular the transpose of the minimal
realization at $\delta^*$ is the maximal one at $\delta$. This follows
by testing against the core and then passing to the graph closure.
At $\delta_E$ the target space is ordinary $L^2$ and
$\delta_E^*=-n/2$. At this weight Remark~\ref{hardyverify} identifies
$\Dom_{\min,\delta_E}$ with the completion used in
Proposition~\ref{minimizer}.

\begin{lemma}[Exterior estimate and improvement]\label{exterior}
	For $\delta\in I_n$ one has, beyond a sufficiently large $R_0$,
	\begin{equation}\label{exterity}
		\nm{v}_{H^1_\delta}\le C_\delta\nm{Dv}_{L^2_{\delta-1}},
		\qquad v\in\Cc(\{r>R_0\};S_\sigma).
	\end{equation}
	If $Dv=0$ on the end and $v\in L^2_\delta$ there, then
	$v\in H^1_{\delta'}$ on a smaller end for every $\delta'\in I_n$.
\end{lemma}
\begin{proof}
	We prove first that for every $\lambda<(n-1)/2$ sufficiently far out,
	\begin{equation}\label{middle}
		\lambda\nm{r^{-1/2}v}_2\le\nm{r^{1/2}Dv}_2 .
	\end{equation}
	We use positive $\lambda$. The accompanying derivative estimate is
	\begin{equation}\label{middlenabla}
		\nm{r^{1/2}\nabla v}_2
		\le\nm{r^{1/2}Dv}_2+C\nm{r^{-1/2}v}_2 ,
	\end{equation}
	by the compact Lichnerowicz inequality applied to $r^{1/2}v$.
	This holds for the model and for $g$.
	
	\smallskip\noindent\emph{Cones.}
	In radial parallel identification, with $t=\log r$ and
	$v=r^{-(n-1)/2}u$, the two squared norms in \eqref{middle} become
	\[
	\int_{\R\times Y}|u|^2\dt\,\dd A_Y,\qquad
	\int_{\R\times Y}|(\partial_t+D_Y)u|^2\dt\,\dd A_Y .
	\]
	Here $D_Y$ is the self-adjoint link Dirac operator on the restricted
	module, with the sign determined by radial Clifford multiplication.
	The cross term integrates to zero. Ricci flatness gives
	$R_Y=(n-1)(n-2)$. The integrated Lichnerowicz identity and the
	Clifford trace estimate in dimension $n-1$ give
	$\nm{D_Yu}^2\ge (n-1)^2\nm{u}^2/4$. This proves
	\eqref{middle} with the endpoint constant on the cone.
	
	\smallskip\noindent\emph{Products.}
	Project onto the kernel of the fiber Dirac operator. By compactness
	and Ricci flatness its elements are parallel. The splitting is
	orthogonal, is preserved by the product Dirac operator and commutes
	with $r$. The kernel block is the Euclidean calculation above. On
	the complement the first positive eigenvalue of the squared fiber
	Dirac operator gives
	$\nm{\nabla(r^{1/2}v)}_2\ge c_0\nm{r^{1/2}v}_2$ for some $c_0>0$.
	Lichnerowicz and the derivative of $r^{1/2}$ give
	$\nm{r^{1/2}Dv}_2\ge(c_0R_0-C)\nm{r^{-1/2}v}_2$ there.
	
	\smallskip\noindent\emph{The circle bundle \eqref{gh}.}
	Use the periodic spin lift of the global coframe from
	Section~\ref{models}. The circle average and its orthogonal complement
	are preserved by the model Dirac operator. In this coframe the
	orthonormal horizontal fields are $h^{-1/2}$ times horizontal lifts of
	the Cartesian fields, and the vertical field is $h^{1/2}\ell^{-1}
	\partial_\varphi$. Their bracket coefficients are $O(r^{-2})$,
	since they involve $\dd h$ and $\dd\eta$. Thus on invariant coefficients
	\[
	D_{\bar b}=h^{-1/2}D_{\R^3}+O(r^{-2}),\qquad
	\dd V_{\bar b}=h\,\dd V_{\R^3}\,\eta
	\]
	in fiber integration. The Euclidean estimate gives
	\eqref{middle} with any $\lambda<1$ far out. On mean-zero sections,
	the vertical covariant derivative differs from
	$h^{1/2}\ell^{-1}\partial_\varphi$ by $O(r^{-2})$.
	The circle Poincar\'e inequality supplies the same positive $c_0$
	as in the product proof after decreasing it if necessary.
	
	\smallskip\noindent\emph{Perturbation and weights.}
	In the symmetric gauge the principal coefficients differ by
	$O(r^{-\tau})$ and the connection term by $O(r^{-1-\tau})$.
	Thus the difference in the right norm of \eqref{middle} is bounded by
	\[
	C R_0^{-\tau}\bigl(\nm{r^{1/2}\bar\nabla v}_2+
	\nm{r^{-1/2}v}_2\bigr)
	\]
	up to the uniformly small change of measure. Equation
	\eqref{middlenabla} for the model absorbs this error after taking
	a slightly larger model constant. This step does not require $g$
	to preserve the fiber splitting.
	
	For $a=\delta_c-\delta$ apply \eqref{middle} to $r^a v$ and transfer
	the differentiated weight to the left. Since $|\dd r|_g=1+o(1)$,
	we can choose $\lambda>|a|$ and absorb the term
	$|a|(1+o(1))\nm{r^{a-1/2}v}_2$. The remaining norms have weights
	$a-1/2=-\delta-n/2$ and $a+1/2=1-\delta-n/2$.
	Using \eqref{middlenabla} proves \eqref{exterity}.
	
	For improvement it suffices to take $\delta'<\delta$. Let
	$a'=\delta_c-\delta'>a$ and choose $\lambda>\max(|a|,|a'|)$
	below $(n-1)/2$. Replace $r^a$ by the continuous weight
	\[
	w_L(r)=\begin{cases}
		r^{a'} & r\le L,\\
		L^{a'-a} r^a & r>L .
	\end{cases}
	\]
	Its logarithmic slope is bounded by $\max(|a|,|a'|)$, so the same
	absorption works uniformly in $L$ by Lipschitz approximation.
	Apply this estimate to a harmonic $v$ with fixed inner cutoff and
	outer cutoff at $R>2L$. For fixed $L$ the outer error is bounded by
	$C L^{a'-a}\nm{v}_{L^2_\delta(R<r<2R)}$, tending to zero.
	The inner error is independent of $L$ for large $L$. First let
	$R\to\infty$, then $L\to\infty$ and use Fatou's lemma. The derivative
	estimate follows from the identical weighted use of
	\eqref{middlenabla}.
\end{proof}

The analytic input is the gap in \eqref{middle}.
For a different model it suffices to have this estimate for all
$\lambda<(n-1)/2$, $|\dd r|=1+o(1)$ and the volume comparability
used to exclude nonzero constants at negative weights.

\begin{theorem}[Existence by duality]\label{surj}
	For $\delta\in I_n$ the minimal realization is injective with closed
	range and the maximal realization is onto $L^2_{\delta-1}$ with
	kernel $\K$. In particular for $\delta\in I_n\cap(-\tau,0)$ there
	exists $\psi=\ps+\xi$ with
	\[
	D\psi=0\quad\text{on } X,\qquad \xi\in\Dom_{\max,\delta}.
	\]
	The ambiguity is exactly $\K$. At $\delta=\delta_E$ the correction has
	$\nabla\xi,\xi/r\in L^2$ on the end.
\end{theorem}
\begin{proof}
	Apply \eqref{exterity} to the outer part of a core element and bound
	the cutoff commutator on a fixed annulus. For a compact core $K_1$
	including $\Sigma$ this gives
	\begin{equation}\label{apriori}
		\nm{u}_{L^2_\delta}\le C\bigl(\nm{Du}_{L^2_{\delta-1}}
		+\nm{u}_{L^2(K_1\cap X)}\bigr)
	\end{equation}
	on the minimal graph closure. Restriction to the compact core is
	compact in this graph norm. To see it, let $\theta$ be a compact cutoff
	equal to one near $K_1$. The compact Lichnerowicz inequality controls
	$\nabla(\theta u)$ by the graph norm. Kato bounds $|\theta u|$ in
	the scalar $H^1$ space of the background metric, by approximation
	from the core. Sobolev and H\"older give
	\[
	\int_{T_s(\Sigma)}|\theta u|^2\dv
	\le C\vol(T_s(\Sigma))^{2/m}
	\nm{|\theta u|}_{H^1}^2.
	\]
	This tends uniformly to zero on bounded sets. Away from the tube
	apply Rellich and use a diagonal subsequence. The argument is
	unchanged at crossings.
	
	For $Du=0$, Lemma~\ref{exterior} improves $u$ to $\delta_E$ on
	the end. The section $\chi_Ru$ is locally minimal by closure, and
	$\nm{D(\chi_Ru)}_2\le C\nm{u/r}_{L^2(R<r<2R)}\to0$. Thus $u$ is
	parallel. A nonzero constant norm is excluded by $\delta<0$ and
	the model volume growth. If the compact term in \eqref{apriori}
	could not be removed, there would be a sequence with unit
	$L^2_\delta$ norm and derivative image tending to zero. Compactness
	on $K_1$ and \eqref{apriori} on differences give convergence in the
	graph to a nonzero kernel element. This contradiction proves the
	coercive estimate and closed range.
	
	For $F\in L^2_{\delta-1}$ the functional
	$Du\mapsto\ip{F}{u}_{L^2}$ on the minimal range at $\delta^*$ is
	bounded by $C\nm{F}_{L^2_{\delta-1}}\nm{Du}_{L^2_{\delta^*-1}}$.
	Extend it by Hahn--Banach and represent it by $\xi\in L^2_\delta$
	under the unweighted pairing. Then $D\xi=F$ in distributions.
	By improvement the kernel is the same at every weight in $I_n$,
	including $-n/2$, which is the ordinary $L^2$ weight.
	Finally $D\ps=O(r^{-1-\tau})$ belongs to the indicated target for
	$\delta>-\tau$. Use $F=-D\ps$. For $\delta_E$ apply the exterior
	estimate to cutoffs of $\xi$ and let their outer radii tend to infinity.
\end{proof}

Theorem~\ref{surj} imposes no boundary value at $\Sigma$. In
particular it gives local square integrability there without claiming
an asymptotic expansion. Both $-n/2$ and $\delta_E$ lie in $I_n$ for
$n>2$. In effective dimension two the fundamental decaying mode is
at the $L^2$ threshold and the flux \eqref{mass} vanishes for a positive
decay rate and slice area $O(r)$.

\section{Traces at twisted bolts}\label{boundary}

\subsection{The normal cone}
Write $g_c=\dd s^2+c^2s^2\dd\varphi^2$, $c>0$, with orthonormal
polar frame $e_1=\partial_s$, $e_2=(cs)^{-1}\partial_\varphi$.
On a toric cone $c=e^{-\vartheta}$ in the angle convention of
\cite{AKK}. The polar frequencies belong to $\mathcal L=\Z$ in
the twisted structure and $\mathcal L=\Z+\frac12$ in the extending
structure.

\begin{lemma}[Normal exponents and Hardy constant]\label{cone}
	With $c_j=\Cl(e_j)$, the normal operator and angular covariant
	derivative are
	\[
	D_c=c_1\left(\partial_s+\frac1{2s}\right)
	+\frac{c_2}{cs}\partial_\varphi,\qquad
	\nabla_{\partial_\varphi}=\partial_\varphi+\tfrac c2c_1c_2 .
	\]
	In frequency $\kappa$ the homogeneous harmonic powers are
	$s^{-1/2\pm\kappa/c}$. The powers in the open exponent interval
	$(-1,0)$ are precisely the locally square-integrable homogeneous
	solutions outside the minimal domain at the tip. For compactly
	supported spinors off the tip,
	\begin{equation}\label{coneHardy}
		\int|\nabla v|^2\,\dd V_c\ge
		\frac{\dist(c/2,\mathcal L)^2}{c^2}
		\int\frac{|v|^2}{s^2}\,\dd V_c .
	\end{equation}
	The constant is sharp.
\end{lemma}
\begin{proof}
	The rotation rate of the polar frame is $c$ per unit angle.
	The spin connection therefore has the displayed form. Diagonalize
	$c_1c_2$ with eigenvalues $\pm i$ and insert $s^\lambda e^{i\kappa\varphi}$.
	Square integrability requires $\lambda>-1$. Both covariant derivatives
	of the harmonic mode have norm $|\lambda|s^{\lambda-1}$ for unit
	angular amplitude. A positive exponent is cut off in graph norm at
	the tip, and exponent zero is parallel and admits logarithmic cutoffs.
	For $-1<\lambda<0$ the gradient fails to be square integrable, ruling
	out the minimal closure by the compact flat Lichnerowicz identity.
	The angular part of the squared gradient has multiplier
	$(\kappa\pm c/2)^2/(c^2s^2)$, which proves \eqref{coneHardy} by
	Parseval. On a minimizing angular eigenspace take increasingly long
	cutoffs in $\log s$. The radial Rayleigh quotient tends to zero.
\end{proof}

At a smooth twisted bolt the Hardy constant is $1/4$. The zero
frequency has exponent $-1/2$ for every $c$. Further twisted
frequencies enter the open interval only for $c>2$. In the extending
structure the first pair enters for $c>1$. These calculations concern
the normal operator. Passing to arbitrary sections of the maximal
domain needs an estimate in the tangential directions.

\subsection{A circle action in the collar}\label{collar}
Assume for the remainder of this section that $\Sigma$ consists of
finitely many disjoint twisted components $B$ and $g$ is smooth
elsewhere. On a punctured tubular neighborhood of each $B$ suppose
an isometric circle of period $2\pi$ rotates the normal circles freely.
In radial gauge assume
\begin{equation}\label{coll}
	g=\dd s^2+h_s+f^2(\dd\varphi+\theta_s)^2,\qquad
	f/s\big|_{s=0}=c(y)>0,\qquad
	h'_0=0,\qquad \partial_s(f/s)|_0=0 .
\end{equation}
The families $h_s,f/s,\theta_s$ are smooth to $s=0$ in smooth
bundle charts. For the full trace result assume $\max_B c<2$ on
every component. No condition relates the local circle actions on
different collars. Smooth metrics with such a rotation satisfy
\eqref{coll} by equivariant normal coordinates and the half-turn
symmetry. Conversely the value $c=1$ alone does not imply smoothness
of the filled metric. At a toric corner with a smooth neighboring
rod, rotation in the first factor of $\C^2$ has quotient
$[0,\infty)\times\C$ with coordinates $(|z_1|,z_2)$. The pole is
an ordinary point of the boundary $B$. An adjacent conical rod
would require a different boundary analysis.

Twisting means that the lifted circle has period $2\pi$. In an
invariant frame, write $v=f^{-1/2}u$ and decompose $u$ into
frequencies $\kappa\in\Z$. The factor converts the measure into
$\dd s\,\dd A_{h_s}\,\dd\varphi$. Identify the slice modules by
normal parallel transport for the horizontal metric, and when convenient
multiply by $(\dd A_{h_s}/\dd A_{h_0})^{1/2}$ to fix the density.
This last factor is $1+O(s^2)$. Denote Clifford multiplication by
the radial and unit vertical fields by $J$ and $K$, respectively.
They are constant under these identifications.

\begin{lemma}[Reduced operator]\label{reduced}
	On the $\kappa$th component the conjugated Dirac operator is
	\begin{equation}\label{reducedform}
		\mathbf D_\kappa=J\partial_s+D_{s,\kappa}
		+\frac{i\kappa}{f}K+T_s .
	\end{equation}
	Here $D_{s,\kappa}$ is the self-adjoint tangential Dirac operator
	on the induced module, coupled to the $\kappa$th circle line.
	It anticommutes with $J$ and $K$. The bounded endomorphism $T_s$
	is smooth and $O(s)$. For $\kappa=0$ the module extends to a smooth
	Hermitian bundle $\mathcal E$ on $B$. Writing $D_B=D_{0,0}$, the operator
	\[
	A=JD_B,\qquad A^*=A,\qquad AJ=-JA,\qquad A^2=D_B^2
	\]
	is elliptic. If $\mathbf D_0u=0$ with $u$ smooth to the boundary,
	then $\partial_s u|_0=A u(0)$.
\end{lemma}
\begin{proof}
	Use horizontal lifts $X_a$ of an orthonormal frame on
	$Q=([0,s_0)\times B,\dd s^2+h_s)$ and the unit vertical field $V$.
	Let $\Omega=\dd\theta$ include the radial derivatives. The vertical
	part of $[X_a,X_b]$ is $-f\Omega_{ab}V$ and
	$[X_a,V]=-X_a(\log f)V$. Koszul's formula gives the spin derivatives
	in the invariant frame
	\begin{align*}
		\nabla_{X_a}&=\nabla^{Q,\kappa}_a
		-\tfrac f4\sum_b\Omega_{ab}\Cl(X_b)K,\\
		\nabla_V&=\tfrac{i\kappa}{f}
		+\tfrac f8\sum_{a,b}\Omega_{ab}\Cl(X_a)\Cl(X_b)
		+\tfrac12\Cl(\dd\log f)K .
	\end{align*}
	The horizontal derivative includes the coupling $-i\kappa\theta$.
	Clifford contraction gives $D_{Q,\kappa}$, the vertical frequency,
	$\tfrac12\Cl(\dd\log f)$ and
	$-\tfrac f8\sum\Omega_{ab}\Cl(X_a)\Cl(X_b)K$.
	The derivative of $f^{-1/2}$ cancels the logarithmic term, including
	its tangential component when $c$ varies. Splitting the horizontal
	Dirac operator along the slices adds $J\tr_{h_s}(h_s')/4$, which
	vanishes to first order and is removed by the density identification.
	The curvature term is $O(s)$ by the assumed smooth connection.
	The slice connection preserves the two distinguished normal Clifford
	actions, which anticommute with tangential multiplication. The
	frequency-zero transitions are independent of the vertical coordinate
	and descend to $Q$. This proves the assertions, the last by multiplying
	the equation by $-J$ at $s=0$.
\end{proof}

\subsection{The nonzero modes}\label{nonzero}
A direct estimate proves that the normal exponents give the correct
domain conclusion even when the tangential metric varies.

\begin{prop}[Vanishing of the nonzero-mode trace]\label{nonzeroprop}
	For a fixed $\kappa\ne0$ with
	$\inf_B|\kappa|/c>1/2$, every maximal-domain section in that mode is
	locally minimal at $B$. More precisely, in the fixed-density
	identification, if $u,\mathbf D_\kappa u\in L^2$ then
	\begin{equation}\label{smallann}
		\int_s^{2s}\nm{u(t)}_{L^2(B)}^2\dt=o(s^2).
	\end{equation}
	If $\max c<2$, the full orthogonal complement of the zero mode
	is locally minimal.
\end{prop}
\begin{proof}
	Let $G=\mathbf D_\kappa u$, $Q=i\,\operatorname{sgn}(\kappa)K$
	and $F(s)=\rip{Ju(s)}{Q u(s)}_{L^2(B)}$. The involution $Q$ is
	self-adjoint, anticommutes with $J$ and $D_{s,\kappa}$, and
	$|F|\le\nm{u(s)}^2$. Since $-JQ$ is self-adjoint, differentiation
	gives $F'=2\operatorname{Re}(Ju',Qu)_{L^2(B)}$. Local interior
	regularity justifies this calculation on every closed subinterval
	away from zero. The tangential term has zero real part by
	self-adjointness and anticommutation. Consequently
	\[
	F'=-2\int_B\frac{|\kappa|}{f}|u|^2\da_{h_0}
	+2\operatorname{Re}(G-T_su,Qu)_{L^2(B)} .
	\]
	Choose $1<b_0<2\inf_B|\kappa|/c$. Young's inequality with parameter
	proportional to $1/s$ absorbs the last terms after shrinking the collar.
	For $g_1(s)=\nm{G(s)}^2\in L^1$ this yields
	\begin{equation}\label{differential}
		F'(s)+\frac{b_0}{s}\nm{u(s)}^2\le C s g_1(s).
	\end{equation}
	
	We give both endpoint estimates since a one-sided estimate for $F$
	alone does not suffice. Write $F_\pm=\max(\pm F,0)$. Almost everywhere
	\[
	(s^{b_0}F_+)' \le C s^{b_0+1}g_1,\qquad
	(s^{-b_0}F_-)' \ge -C s^{1-b_0}g_1 .
	\]
	Integrability of $F_+$ gives a sequence decreasing to zero along
	which $s^{b_0}F_+\to0$. Integration gives
	$F_+(s)\le Cs\int_0^s g_1=o(s)$. Integrating the other inequality
	backward from a fixed $s_1$ gives
	\[
	F_-(s)\le C_1 s^{b_0}
	+Cs\int_s^{s_1}(s/t)^{b_0-1}g_1(t)\dt=o(s)
	\]
	by dominated convergence. Now integrate \eqref{differential} on
	$[s,2s]$ to obtain \eqref{smallann}. A cutoff with derivative
	$O(s^{-1})$ on that annulus has commutator tending to zero in $L^2$.
	After localization away from the outer edge this proves minimality.
	Finally finite Fourier sums converge in maximal graph norm since
	the circle commutes with the operator. Closedness of the minimal
	domain proves the assertion for the entire complement, without
	a uniform bound on the individual cutoff radii.
\end{proof}

\begin{cor}[Active rods]\label{weightcor}
	In the setting of Theorem~\ref{weightintro}, choose a model parallel
	spinor of weight $w$. The projection $\Pi F_{\psi_0}$ has minimal
	domain near every twisted bolt outside
	\[
	S_w=\{j:2\le j\le N,\ w(v_j)=0\}\subset S(\eps).
	\]
	If $S_w$ is empty then $\Pi F_{\psi_0}=0$.
\end{cor}
\begin{proof}
	Use the lifted torus, taking its double cover if necessary.
	Its weights obey $e^{2\pi i w(v)}=(-1)^{\eps(v)}$. Choose an
	equivariant cutoff of the prescribed weight. The invariant metric
	makes the symmetric gauge equivariant and $\Pi$ commutes with
	the action. Hence the restriction of $\eta=\Pi F_{\psi_0}$ to a
	twisted collar has frequency $w(v_j)\in\Z$. For nonzero frequency
	apply Proposition~\ref{nonzeroprop}. If all these frequencies are
	nonzero, $\chi_R\eta$ belongs to the minimal domain by localization.
	Lichnerowicz gives $\nm{\nabla(\chi_R\eta)}_2\le
	C R^{-1}\nm{\eta}_2$. Thus $\eta$ is parallel and zero by infinite
	volume. Equation \eqref{mainineq} and Corollary~\ref{alf} give the bounds
	of Theorem~\ref{weightintro}. These ends are nonparabolic by
	Remark~\ref{hardyverify}. If there is a twisted bolt, strictness
	follows from Theorem~\ref{rigid} in the smooth case and from
	Proposition~\ref{conerigidity} in the conical case, since the
	vanishing capacity of the chosen datum implies $\Dcap_\sigma(\Sigma)=0$.
\end{proof}

\subsection{The full trace and two elliptic conditions}
Let $A$ denote the direct sum of the operators in Lemma~\ref{reduced}.
Write $V_I$ for its spectral subspace on the interval $I$, with
$H^s(V_I)$ defined by the spectral weight $(1+A^2)^{s/2}$.
For a component $B$ let $P_0^B$ denote the circle average on its
collar. On smooth reduced data put
\[
\tau_B v=(f^{1/2}P_0^Bv)|_{s=0},\qquad
\tau v=(\tau_Bv)_B,\qquad
\Ht=H^{-1/2}(V_{<0})\oplus H^{1/2}(V_{\ge0}).
\]
The sign follows already on a product collar, where the solutions
are $e^{sA}u(0)$ and the negative eigenspaces decay into the interior.

\begin{theorem}[Boundary data]\label{trace}
	Assume the hypotheses of Theorem~\ref{surj} and \eqref{coll} with
	$\max c<2$ at all twisted components. For $\delta\in I_n$ the following
	statements hold.
	\begin{enumerate}
		\item The map $\tau:\Dom_{\max,\delta}\to\Ht$ is bounded and onto,
		has a bounded right inverse supported in the collars and has kernel
		$\Dom_{\min,\delta}$. For complementary weights,
		\begin{equation}\label{green}
			(Du,v)_{L^2}-(u,Dv)_{L^2}
			=-2\pi\sum_B\ip{J\tau_Bu}{\tau_Bv}_B .
		\end{equation}
		The right side uses Sobolev duality.
		\item In even dimension let
		$\Lambda=H^{1/2}(V_{>0})\oplus\ker A^+$, where $A^\pm$ are the
		restrictions to the two ambient chiralities. Let $P$ project onto
		$V_{<0}\oplus\ker A^-$. The realization with $\tau u\in\Lambda$
		is Fredholm of index zero. Its kernel $\K_\Lambda$ is independent of
		$\delta$. For $D\ps\in L^2_{\delta-1}$ and $\beta\in P\Ht$, a solution
		$\psi=\ps+\xi$, $\xi\in\Dom_{\max,\delta}$, of
		\[
		D\psi=0,\qquad P\tau\psi=\beta
		\]
		exists precisely when
		\begin{equation}\label{compat}
			(D\ps+D\mathcal R\beta,k)_{L^2}=0
			\quad\text{for all } k\in\K_\Lambda ,
		\end{equation}
		where $\mathcal R$ is any collar right inverse. The ambiguity is
		$\K_\Lambda$.
		\item In every dimension the local condition
		$iJ\tau_Bu=\tau_Bu$ on all components gives an isomorphism onto
		$L^2_{\delta-1}$. The same holds with the common opposite sign.
		In particular one can prescribe the complementary half of each
		trace smoothly and obtain a unique harmonic spinor with the required
		asymptotics whenever $D\ps\in L^2_{\delta-1}$.
	\end{enumerate}
	For smooth prescribed data the zero mode of a harmonic solution
	satisfies, with $u_0=\tau_B\psi$,
	\begin{equation}\label{expansion}
		P_0^B\psi=f^{-1/2}\bigl(u_0+s A u_0+O(s^2)\bigr)
		=s^{-1/2}c^{-1/2}u_0+s^{1/2}c^{-1/2}Au_0+O(s^{3/2}).
	\end{equation}
	The coefficients are smooth on $B$. This is an expansion of the
	whole spinor in a circle-invariant sector at that bolt.
\end{theorem}

\begin{proof}
	\emph{Trace and Green pairing.}
	The zero mode is an ordinary first-order elliptic system on a compact
	collar after the conjugation in Lemma~\ref{reduced}. Its inward
	adapted operator in the conventions of B\"ar--Ballmann is $-A$,
	since the leading form is $J(\partial_s-A)$. Apply
	\cite[Theorem 6.7 and \S7]{BB} with a cutoff away from the artificial
	outer boundary. This gives $\Ht$, the trace extension and its minimal
	kernel on the zero mode. Proposition~\ref{nonzeroprop} accounts for
	all remaining frequencies. Cutoffs at infinity converge in the
	weighted graph norm because their derivative error is bounded by
	the $L^2_\delta$ norm on an escaping annulus. This proves the global
	kernel assertion. The outward normal of the truncated complement
	is $-\partial_s$ at a bolt. Integrating the vertical variable gives
	the factor $2\pi$ in \eqref{green}. For the term at infinity the
	cutoff commutator is bounded by a constant times the product of
	the $L^2_\delta$ and $L^2_{\delta^*}$ tails. The two summands of
	$\Ht$ pair continuously after $J$ exchanges positive and negative
	spectra. This justifies the formula by continuity.
	
	\smallskip\noindent\emph{Fredholm property.}
	The spectral condition is elliptic for $-A$. It is its own Green
	annihilator because $J$ exchanges $V_{>0}$ with $V_{<0}$ and
	$\ker A^+$ with $\ker A^-$. The two local subbundles of $iJ$ are
	elliptic as well. Indeed $iJ$ anticommutes with the tangential
	principal symbol, so its eigenspaces project isomorphically to
	each of the two symbol spectral subspaces for nonzero covectors.
	Their Green annihilators are the opposite subbundles.
	These are respectively spectral and local elliptic conditions as
	in \cite[\S\S7.3--7.6]{BB}. The local condition on a distributional
	trace forces $H^{1/2}$ regularity since $iJ$ interchanges the two
	nonzero spectral halves. This argument uses the full complex Green
	pairing, including its imaginary part.
	
	For either condition the zero-mode collar estimate controls the
	$H^1$ norm of the conjugated, localized section by its $L^2$ graph
	norm, by the elliptic boundary estimate of \cite{BB}. Thus a
	graph-bounded sequence is precompact in $L^2$ on a smaller collar
	in this mode. The complementary part after radial localization is
	minimal by Proposition~\ref{nonzeroprop}. Its compactness follows
	from the Kato--Sobolev argument of Theorem~\ref{surj}, since circle
	projection is bounded in graph norm. Combine these facts with ordinary
	interior compactness and \eqref{apriori}, which uses only the end
	cutoff. The kernel is finite dimensional by compactness of its unit
	ball. On a closed complement of the kernel the contradiction argument
	after \eqref{apriori} gives closed range. Applying the same estimates
	to the Green annihilator at $\delta^*$ gives finite cokernel. Indeed
	testing first against the core makes every annihilator a maximal
	solution, and \eqref{green} with surjective trace gives exactly the
	adjoint boundary condition. Lemma~\ref{exterior} identifies each
	homogeneous kernel at all weights with its $L^2$ realization.
	For $\Lambda$ this gives index zero. Subtracting
	$\ps+\mathcal R\beta$ reduces the inhomogeneous problem to this
	realization and proves \eqref{compat}.
	
	\smallskip\noindent\emph{The local condition.}
	For a kernel element $k$ of either sign use \eqref{green} with
	$u=v=k$, legitimate by weight improvement. Its right side is a
	fixed nonzero imaginary constant times $\sum_B\nm{\tau_Bk}_2^2$,
	so all traces vanish. The minimal injectivity of Theorem~\ref{surj}
	gives $k=0$. The opposite sign has the same property, which proves
	surjectivity. Smooth data in the complementary subbundle have smooth
	collar extensions. Subtract one and solve the homogeneous boundary
	problem. Elliptic regularity for the reduced zero mode, for either
	choice of elliptic condition, gives smoothness up to $s=0$. Now
	Lemma~\ref{reduced} and $f=cs+O(s^3)$ give \eqref{expansion}.
\end{proof}

In particular the spectral obstruction in \eqref{compat} never
prevents existence if the prescribed half can be chosen freely.
One may simply take the spectral projection of the trace of the local
solution. This argument does not assert $\K_\Lambda=0$.
If a global torus action is present, all the constructions commute
with it for invariant collars. In a specified weight the traces must
lie in the corresponding residual weight spaces on the bolts.
For a single global circle and invariant data, uniqueness for the
local condition gives an invariant solution. For a spectral solution,
averaging gives the same conclusion when the prescribed data are
invariant. Local circle symmetry alone does not force invariance
of the full solution.

\section{Renormalized energy and the bolt form}\label{energy}

Assume the hypotheses of Theorem~\ref{trace}, with $R_g$ bounded near
the bolts. Take $\phi=\ps+\xi$ smooth on $X$ with $\nabla\xi,\xi/r\in
L^2$ at infinity, $D\phi\in L^2$ and $R_g|\phi|^2\in L^1$. Near the
bolts assume $\phi$ is locally maximal and its conjugated zero modes
are smooth up to the boundary. The solutions with smooth boundary data
at $\delta_E$ satisfy these assumptions. In fact the scalar term near
the bolts follows from boundedness and local square integrability.
At infinity apply Lichnerowicz to finite annular truncations of
$\xi$ with fixed inner cutoff. Their Dirac norms are bounded by
$\nm{D\xi}_2$ there and the cutoff errors controlled by $\xi/r$.
Fatou's lemma gives $R_g^{1/2}\xi\in L^2$ on the end.

\subsection{Two subtractions}
Use distance tubes $T_\epsilon$ about all components, and write
$u_B=\tau_B\phi$, $b_B=c^{-1/2}u_B$. The first subtraction uses the
actual boundary value at radius $\epsilon$,
\begin{equation}\label{boundaryenergy}
	E(\phi)=\lim_{\epsilon\downarrow0}
	\left[\int_{X\setminus T_\epsilon}|\nabla\phi|^2\dv
	-\frac{1}{2\epsilon}\int_{\partial T_\epsilon}|\phi|^2\da_g\right].
\end{equation}
The second subtracts only the coefficient of the negative power,
\begin{equation}\label{finitepart}
	\FP\int_X|\nabla\phi|^2\dv
	=\lim_{\epsilon\downarrow0}
	\left[\int_{X\setminus T_\epsilon}|\nabla\phi|^2\dv
	-\frac{\pi}{\epsilon}\sum_B\nm{u_B}_{L^2(B)}^2\right].
\end{equation}

\begin{theorem}[Renormalized identities]\label{renorm}
	Both limits exist. For the boundary subtraction,
	\begin{align}
		\pi\Mref(g)|\psi_0|^2
		&=E(\phi)+\tfrac14\int_X R_g|\phi|^2\dv-\nm{D\phi}_2^2
		+2\pi\sum_B\rip{Au_B}{u_B}_{L^2(B)} .\label{boltform}
	\end{align}
	The last pairing on each component is
	$\int_B c\,\rip{Ab_B}{b_B}\da_{h_0}$. If $D\psi=0$, then
	\begin{align}
		\pi\Mref(g)|\psi_0|^2
		&=\FP\int_X|\nabla\psi|^2\dv+\tfrac14\int_X R_g|\psi|^2\dv ,
		\label{harmfp}\\
		\FP\int_X|\nabla\psi|^2\dv
		&=E(\psi)+2\pi\sum_B\rip{A\tau_B\psi}{\tau_B\psi}_{L^2(B)} .
		\label{difference}
	\end{align}
	A nonzero trace gives a divergence of order $\epsilon^{-1}$ in the
	ordinary Dirichlet energy of a harmonic spinor.
\end{theorem}
\begin{proof}
	At infinity replace
	$\phi$ by $\ps+\chi_R\xi$. The differences in the derivative norms
	on the end are controlled by the tails of $\nabla\xi$ and $\xi/r$,
	since $|\dd\chi_R|\le C/r$ on the transition annulus. The scalar
	term converges by its assumed integrability and that of
	$R_g|\ps|^2$. Taking the outer flux first for the modified spinor
	and then $R\to\infty$ gives the value in Lemma~\ref{flux} for
	each fixed inner tube.
	
	Consider initially a zero mode and use the uncorrected slice measure,
	writing $u=f^{1/2}\phi$. With normal $-\partial_s$ the conormal
	expression on the tube is
	\[
	(\nabla_{-\partial_s}-JD)\phi
	=f^{-1/2}\left(\frac{f'}{2f}u-JD_{s,0}u+O(s)u\right).
	\]
	Indeed the radial derivatives cancel, and the horizontal spin
	connection along the radial direction contributes $O(s)$ in the
	identification of Lemma~\ref{reduced}. Because
	$f'/f=s^{-1}+O(s)$ and the integrated fiber measure is
	$2\pi f\da_{h_s}$, the inner flux equals
	\begin{equation}\label{innerflux}
		\frac1{2s}\int_{\partial T_s(B)}|\phi|^2\da_g
		-2\pi\rip{Au_B}{u_B}_{L^2(B)}+o(1).
	\end{equation}
	Move this inner flux to the volume side. This proves
	\eqref{boundaryenergy} and \eqref{boltform} in the zero mode.
	The real expectation of $[A,\sqrt c]=J\Cl(\dd_B\sqrt c)$ vanishes
	pointwise, giving the stated expression in $b_B$.
	
	For completeness consider the complementary modes $v=(1-P_0^B)\phi$.
	After collar localization they are minimal by
	Proposition~\ref{nonzeroprop}, so their gradients are square integrable
	by Lichnerowicz. We claim that
	\begin{equation}\label{minsmall}
		\int_{\partial T_s(B)} |v|^2\da_g=o(s).
	\end{equation}
	In the unit vertical derivative from Lemma~\ref{reduced}, the
	singular matrix in frequency $\kappa$ is
	$i\kappa/f+(f'/2f)JK$ and the other terms are uniformly bounded.
	For $|\kappa|\ge1$ its smallest singular value is at least $c_*/s$
	for some $c_*>0$ on a sufficiently small collar, because
	$1/\max c>1/2$. Summing over the circle gives $v/s\in L^2$.
	In fixed density the section
	$w=(\dd A_{h_s}/\dd A_{h_0})^{1/2}f^{1/2}v$ thus has $w/s$ and
	$\partial_s w$ in $L^2(\dd s;L^2(B\times S^1))$, interpreted in
	bundle charts. The latter follows by differentiating the two
	density factors and using the radial covariant derivative.
	Its $H^1$ trace is zero since $w/s\in L^2$. Cauchy--Schwarz gives
	$\nm{w(s)}^2\le s\int_0^s\nm{w'(t)}^2\dt=o(s)$ as claimed.
	
	The integrated cross terms vanish by circle orthogonality. To see
	that there is no remaining inner flux from $v$, multiply $v$ by a
	fixed radial cutoff equal to one near the bolt and zero near the
	outer edge of the collar. The resulting minimal section satisfies
	the integrated Lichnerowicz identity with zero total boundary term
	by approximation. Apply the truncated identity to this section and
	pass to the limit using finiteness of its three volume terms.
	Hence its inner flux tends to zero. This and \eqref{minsmall}
	establish \eqref{boltform} for the full spinor.
	
	Finally the zero mode has $u(s)=u_B+s u'_B+O(s^2)$ and
	$\dd A_{h_s}=(1+O(s^2))\dd A_{h_0}$. It follows that
	\begin{equation}\label{jet}
		\frac1{2s}\int_{\partial T_s(B)}|\phi|^2\da_g
		=\frac\pi s\nm{u_B}^2+2\pi\rip{u'_B}{u_B}_{L^2(B)}+o(1).
	\end{equation}
	This proves existence of the second limit. For a harmonic spinor
	$u'_B=Au_B$ by \eqref{expansion}. Substitution proves
	\eqref{harmfp} and \eqref{difference}.
\end{proof}

The cancellation can also be seen in the harmonic zero-mode flux,
which is
\[
-\tfrac12\int_{\partial T_s(B)}\partial_s|\psi|^2\da_g
=\pi\int_B\bigl((f'/f)|u|^2-\partial_s|u|^2\bigr)\da_{h_s}
=\frac{\pi}{s}\nm{u_B}^2+O(s).
\]
There is no constant term in this flux. A boundary term occurs in
\eqref{boltform} because \eqref{boundaryenergy} also subtracts the
constant term of \eqref{jet}. The finite part in \eqref{harmfp}
has no positivity property. Indeed it is negative for every negative
relative mass example with nonzero datum and $R_g\ge0$. If the trace
is in $\Lambda$, then the bolt pairing is nonnegative. If it belongs
to one of the two $iJ$ subbundles, the pairing is zero because $A$
anticommutes with $iJ$.

\begin{remark}[Choice of distance and first jets]
	If $f=cs+ds^2+O(s^3)$ and
	$\dd A_{h_s}=(1+H_0s+O(s^2))\dd A_{h_0}$, the harmonic zero-mode
	flux has constant term $\pi\int_B(d/c+H_0)|u_B|^2\da_{h_0}$.
	Also a defining function differing from distance by a quadratic
	term changes a subtraction of order $s^{-1}$ by a finite amount.
	Equations \eqref{finitepart} and \eqref{harmfp} use distance and
	the jets in \eqref{coll}. For instance, on the Euclidean exterior
	of the unit ball in $\R^3$ take $f=1-1/r$. Although $\Delta f=0$
	and $f'(1)=1$, the boundary sphere is not totally geodesic and
	$f=(r-1)-(r-1)^2+\cdots$.
\end{remark}

\subsection{The quotient identity}
For \eqref{static} an invariant $\phi=f^{-1/2}\chi$ has
$|\chi_\infty|^2=\ell|\psi_0|^2$. Its derivative satisfies
\begin{align*}
	f|\nabla\phi|^2
	&=|\nabla^h\chi-\tfrac12\dd\log f\otimes\chi|^2
	+\tfrac14|\dd\log f|^2|\chi|^2,\\
	f\bigl(|\nabla\phi|^2+\tfrac14R_g|\phi|^2\bigr)
	&=|\nabla^h\chi|^2+\tfrac14R_h|\chi|^2
	-\tfrac12\dive_h(|\chi|^2\nabla^h\log f).
\end{align*}
The inner divergence flux cancels the subtraction in
\eqref{boundaryenergy}, since $f'/f=s^{-1}+O(s)$.
The outer term after integration over the circle is
$-\pi(n-2)\omega_{n-1}\mu_f|\chi_\infty|^2$. The calculation follows
first for data fixed in the symmetric gauge at infinity, then by the
cutoffs of Theorem~\ref{renorm}. Assume here $R_h|\chi|^2$ is absolutely
integrable, as happens for data fixed at infinity or for the usual
second-order decay and energy-class corrections. Substituting
\eqref{staticmass} into \eqref{boltform}, using
$\nm{D_g\phi}^2=2\pi\nm{D_h\chi}^2$, cancels the $\mu_f$ terms and yields
\begin{equation}\label{quotient}
	\begin{aligned}
		\tfrac12(n-1)\omega_{n-1}m_N|\chi_\infty|^2
		={}&\int_N\bigl(|\nabla^h\chi|^2+\tfrac14R_h|\chi|^2
		-|D_h\chi|^2\bigr)\,\dd V_h\\
		&+\int_B\rip{A\chi}{\chi}\da_h .
	\end{aligned}
\end{equation}
This is the boundary Witten identity in dimension $n$.
The quotient scalar curvature can be negative even when $R_g=0$,
as the value $2q/r^4$ in Section~\ref{rn} shows.

\subsection{Trial extensions and excision}
A finite-radius estimate makes the effect of retaining the gradient
term explicit. We give it for one collar. Disjoint collars add their
contributions.

\begin{prop}[Trial cost]\label{cost}
	For a smooth section $b$ on $B$, transport $b$ in the reduced radial
	frame and let $\phi=h(s)b$ in $0<s<\delta$, with $h(\delta)=1$,
	$h(0)=0$. Suppose $w=\sqrt s\,h$ is absolutely continuous with
	$w(0)=0$ and $\int_0^\delta |w'|^2\ds\le C_0$ uniformly. For real
	profiles,
	\begin{align*}
		\int_{T_\delta}|D\phi|^2\dv
		&=2\pi\int_B c|b|^2\da_{h_0}
		\int_0^\delta |w'|^2\ds+O(\delta)\nm b_{H^1(B)}^2,\\
		\int_{T_\delta}(|\nabla\phi|^2-|D\phi|^2)\dv
		&=-\pi\int_B c|b|^2\da_{h_0}+O(\delta)\nm b_{H^1(B)}^2.
	\end{align*}
	The least radial factor is one and is attained by
	$h(s)=\sqrt{s/\delta}$.
\end{prop}
\begin{proof}
	The radial Dirac factor is $h'+h/(2s)=w'/\sqrt s$.
	The leading radial and angular parts of the squared gradient are
	$(|h'|^2+h^2/(4s^2))|b|^2$. In the volume density $2\pi cs$
	their difference from the squared radial Dirac term is
	$-2\pi c h h'|b|^2$. Its integral gives the stated endpoint term.
	For the errors, $\int w^2\ds\le\delta^2\int|w'|^2\ds$ and the
	one-dimensional Hardy inequality
	$\int w^2/s^2\ds\le4\int|w'|^2\ds$ control all radial factors.
	The bounded tangential factors have $L^2$ norm at most
	$C\delta\nm b_{H^1}$ in the collar, and their cross terms are
	$O(\delta)\nm b_{H^1}^2$ by Cauchy--Schwarz. The density correction
	is $O(s^2)$ relative to its leading value, and the remaining singular
	coefficients differ from their leading values by bounded terms.
	Finally $\int|w'|^2\ds\ge |w(\delta)|^2/\delta=1$, with equality
	only for linear $w$.
\end{proof}

For an exterior trial spinor $\phi_{\rm out}$ equal to the model datum
near infinity and invariant on the boundary with value $b$, the
minimizing radial profile provides a continuous piecewise $H^1$
extension away from the bolt. It is minimal at the bolt by the cutoff
estimate in Theorem~\ref{radcap}. Smoothing the seam in $H^1$ and
using \eqref{mainineq} gives
\[
\pi\Mref|\psi_0|^2\ge-\alpha_m\left(
\nm{D\phi_{\rm out}}_2^2+2\pi\int_B c|b|^2\da_{h_0}
+C\delta\nm b_{H^1}^2\right).
\]
The error retains the boundary norm, which need not be uniform in
the tube radius.

\begin{prop}[Harmonic spinors on an excised tube]\label{mit}
	Let $\Omega_\delta=M\setminus T_\delta^\circ$ have smooth compact
	inner boundary, outward normal $\nu$ there and the ends of
	Section~\ref{weighted}. For each sufficiently small fixed $\delta>0$
	there is a unique harmonic spinor $\phi_\delta$ with
	$\phi_\delta-\ps\in H^1_{\delta_E}$ and
	$i\Cl(\nu)\phi_\delta=\phi_\delta$ on the inner boundary. With
	$H_{\partial}=\dive_{\partial\Omega_\delta}\nu$,
	\begin{equation}\label{mitid}
		\pi\Mref(g)|\psi_0|^2=
		\int_{\Omega_\delta}(|\nabla\phi_\delta|^2+
		\tfrac14 R_g|\phi_\delta|^2)\dv
		+\tfrac12\int_{\partial T_\delta} H_{\partial}|\phi_\delta|^2\da_g .
	\end{equation}
	In particular if $R_g\ge0$ then
	\[
	\Mref(g)|\psi_0|^2\ge
	-(1+C\delta^2)\sum_B\int_B c\,\overline{|\phi_\delta|^2}\da_{h_0},
	\]
	where the bar denotes the circle average at distance $\delta$.
\end{prop}
\begin{proof}
	For fixed $\delta$ the ordinary local boundary projector is elliptic,
	by the same principal-symbol argument as in Theorem~\ref{trace}.
	The compact boundary estimate and Lemma~\ref{exterior} give closed
	range and finite kernel and cokernel as there, with opposite sign
	for the transpose. Every homogeneous solution improves to $L^2$.
	The imaginary part of Green's formula with that solution in both
	slots forces its boundary trace to vanish. It then belongs to the
	minimal domain at this regular boundary, since an $H^1$ section with
	zero trace is approximable by interior sections. The cutoff
	Lichnerowicz argument gives zero for either sign. Thus the
	inhomogeneous problem for the correction is invertible.
	
	Define the tangential Dirac operator $D_\partial$ by the hypersurface
	formula $\nabla_\nu+\Cl(\nu)D=D_\partial-H_\partial/2$.
	It anticommutes with $\Cl(\nu)$ by the induced Clifford connection.
	The boundary condition makes its quadratic pairing vanish.
	Integration by parts gives \eqref{mitid}. Finally
	$H_\partial=-1/\delta+O(\delta)$ and
	$\dd A_g=\delta c(1+O(\delta^2))\,\dd\varphi\,\dd A_{h_0}$ by
	\eqref{coll}. Dropping the nonnegative integral gives the estimate.
\end{proof}

The constant in the geometric error is independent of the solution
for a fixed collar. Solvability supplies no upper bound on the circle
average by $|\psi_0|^2$. Corollary~\ref{area} precludes such a bound
uniformly over the scalar-flat family for arbitrarily small tubes.

\section{Comparison with rod data}\label{comparison}

\subsection{The comparison geometry}
Suppose now that $(M,g)$ meets the hypotheses of
Alaee--Khuri--Kunduri \cite[Theorem 1.7]{AKK}. In particular it is
a simply connected toric ALE, ALF-$A_k$ or $\mathrm{AF}_{\beta\ell}$
four-manifold with nonnegative integrable scalar curvature and their
asymptotic and axis regularity. They allow specified conical and
corner singularities along finite axes. Let $g_o$ be the comparison
instanton with the same asymptotic structure and rod data, including
the rod intervals. Their theorem states
\begin{equation}\label{akk}
	\M_b(g)-\M_b(g_o)\ \ge\
	2\pi\sum_j\int_{\Gamma_j}(\vartheta_j-\vartheta_{o,j})\,\dd z ,
\end{equation}
with equality precisely for the comparison geometry up to isometry.
The spinorial argument needs no comparison instanton. Where both
theorems apply, their joint conclusion is
\[
\M_b(g)\ge\max\left\{
\M_b(g_o)+2\pi\sum_j\int_{\Gamma_j}
(\vartheta_j-\vartheta_{o,j})\,\dd z,\quad
\M_b(\bar b)-\frac3{4\pi}\Dcap_\sigma(\Sigma)
\right\}.
\]
The first entry uses every rod. The second uses only the flux of
harmonic spinors in the sectors determined by the parallel data.
In general a conical axis where the spin structure extends still
needs to be included in the deleted set if the metric is singular
there. Corollary~\ref{weightcor} assumes smoothness at such axes.

To relate the geometric data, use Brill coordinates with orbit metric
$e^{2\alpha}(\dd\rho^2+\dd z^2)$ and fiber Gram matrix
$G=\rho e^Z\Phi$, $\det\Phi=1$. The defect on a rod of generator $v$
is defined by $e^\vartheta=\lim_{\rho\to0}\rho e^\alpha/\sqrt{G(v,v)}$.
Choose an integral basis beginning with $v$. At a regular interior
point of the rod, write $G_{11}=a_{11}\rho^2+o(\rho^2)$,
$G_{12}=O(\rho^2)$, $G_{22}=a_{22}+o(1)$. Then
$e^{2Z}=a_{11}a_{22}$ there. The area density of the bolt is
$e^\alpha\sqrt{a_{22}}=e^{\vartheta+Z}$, also in the presence of
a connection term in the remaining circle coordinate. Consequently
\begin{equation}\label{rodarea}
	\area_g(B_j)=2\pi\int_{\Gamma_j}e^{\vartheta_j+Z}\,\dd z .
\end{equation}
In particular smoothness of the axis sets $\vartheta_j=0$ and
leaves the function $Z$. Ignoring $Z$ would identify area with
a multiple of rod length without justification.

\subsection{One finite rod}
There is an explicit comparison for all smooth metrics of
Theorem~\ref{radcap} in dimension four with the asymptotics of
\cite{AKK}. Use polar angle $\theta$ on $S^2$ and the azimuthal
circle as the first torus generator. Isothermal orbit coordinates
with the prescribed normalization are
\begin{equation}\label{jouk}
	\rho=\ell(t-a^2/t)\sin\theta,\qquad
	z=\ell(t+a^2/t)\cos\theta.
\end{equation}
Indeed $z+i\rho=\ell(\zeta+a^2/\zeta)$ with $\zeta=te^{i\theta}$
maps the exterior upper half-disc domain conformally onto the upper
half-plane. Its derivative is nonzero in the interior. Each interior
value has just one preimage there since the two roots have product
$a^2$ and the exterior root lies in the upper half-plane.
The orbit metric is $H(t)^2|\dd\zeta|^2$ and the normalization at
infinity is $\rho\sim\ell t\sin\theta$. The finite rod has length
$4\ell a$ whereas its area is $4\pi a^2 H(a)^2$.

The Schwarzschild comparison metric has mass parameter $2a$, since
its isotropic inner radius is half that parameter. Its cone parameter
is $\ell/(8a)$ and $\M_b(g_o)=8\pi\ell a$. Its axis defect is
$\log(8a/\ell)$. Substitution in \eqref{akk} and \eqref{caprad} gives
two bounds written in the same coordinates,
\begin{equation}\label{both}
	\M_b(g)\ \ge\
	\max\left\{8\pi\ell a\big(1-\log(8a/\ell)\big),\
	-\frac{6\pi\ell}{\displaystyle\int_a^\infty
		H(t)t^{-2}\dt}\right\}.
\end{equation}
For smooth Schwarzschild, $8a=\ell$ and the first entry is exact.
For the sequence of Theorem~\ref{sharp} with $n=3$,
$a_\delta\to\infty$ and
$\int_{a_\delta}^\infty Ht^{-2}\dt\sim1/(2a_\delta)$.
The second entry is asymptotic to the mass $-12\pi\ell a_\delta$,
whereas the first divided by $\ell a_\delta$ tends to $-\infty$.
This explains directly how the rod comparison accommodates bounded
bolt area and arbitrarily negative mass.

\subsection{Reissner--Nordstr\"om and the Schwarzschild comparison}\label{sign}
For the smooth metrics of Section~\ref{rn}, the single finite rod
has length $2\ell\mu$.
Both product spinor weights vanish on its generator $(0,1)$, so
Theorem~\ref{weightintro} does not apply. With $a=\mu/2$,
$r_+=M_0+\mu$ and $\ell=r_+^2/\mu$, \eqref{jouk} gives
\[
\rho=\ell\sqrt{(r-M_0)^2-\mu^2}\sin\theta,\qquad
z=\ell(r-M_0)\cos\theta .
\]
Set $z_1=-\ell\mu$, $z_2=\ell\mu$ and
$R_i=\sqrt{\rho^2+(z-z_i)^2}$. Then
\[
R_1+R_2=2\ell(r-M_0),\qquad
R_1R_2=\ell^2\bigl((r-M_0)^2-\mu^2\cos^2\theta\bigr).
\]
The orbit metric in \cite[(8.20)]{AKK} therefore gives
\[
e^{2\alpha_{\rm RN}}=\frac{r^2}{R_1R_2}
=\frac{(R_1+R_2+2\ell M_0)^2}{4\ell^2R_1R_2}.
\]

This identifies a sign discrepancy in \cite[Lemma 8.1]{AKK}
(version~2). Their parameters $m$ and $c_1$ correspond to $M_0$
and $q$, respectively. Thus the square root in (8.26) is $\sqrt{z_2^2+\ell^2q}=\ell|M_0|$. For $M_0<0$ the
identity above requires $\ell M_0$ in (8.26)--(8.29), in (8.32)
with $L=\ell$, and hence in the defect formulas (8.35) and (8.24).
Indeed, $G_{22}=\ell^2 U(r)$ gives, along the interior of the rod,
\[
e^{\vartheta_{\rm RN}}
=\lim_{r\downarrow r_+}\frac{\rho e^{\alpha_{\rm RN}}}{\ell\sqrt{U(r)}}
=\frac{r_+^2}{\ell\mu}=1 .
\]
The unsigned expression would give $(\mu+|M_0|)^2/(\ell\mu)>1$
for $M_0<0$, contrary to smoothness.

The Schwarzschild instanton with the same rod has mass parameter
$\mu$ and defect $\log(4\mu/\ell)$. The final comparison formula
\cite[(8.37)]{AKK} already uses the signed parameter and remains
valid. Indeed, putting $y=r_+/(2\mu)>0$, the gap in \eqref{akk} is
\[
\M_b(g)-4\pi\ell\mu\bigl(1-\log(4\mu/\ell)\bigr)
=8\pi\ell\mu\,(y-1-\log y)\ge0 ,
\]
with equality precisely at $y=1$, the Schwarzschild metric.

The two bounds in \eqref{both} exchange order within this family.
Dividing by the bolt area $A=4\pi\ell\mu$ and using \eqref{rnratio}
gives, for $x=M_0/\mu>-1$,
\[
\frac{\M_b(g)}{A}=x\ \ge\
\max\left\{1+2\log\frac{1+x}{2},\ -\frac{9}{4(4+3x)}\right\}.
\]
The rod bound is exact at $x=1$. At $x=-2/3$, where
$-\pi\M_b/\Dcap_\sigma(B)$ is maximal, the capacity bound $-9/8$
is strictly stronger than the rod bound $1-2\log 6$.

\subsection{Other examples and normalizations}
For the charged Taub-bolt family in \cite[(8.52)--(8.58)]{AKK} set
$r_+>\ell/4$. At the zero of the vertical coefficient the base sphere
has squared radius $r_+^2-\ell^2/16$. The stated mass in the constant
fiber background is
\[
\M_b=4\pi\ell\left(r_++\frac{\ell}{16}-\frac{r_+^2}{\ell}\right).
\]
Thus $\M_b+\area(B)=4\pi\ell r_+$, and after changing background,
\[
\Mref+\area(B)=4\pi\ell r_+-\pi\ell^2>0 .
\]
At $r_+=\ell/2$ one obtains the ordinary Taub-bolt values
$\Mref=\pi\ell^2/4$ and $\area(B)=3\pi\ell^2/4$.
Taub--NUT has no finite rod and $\Mref=0$. In the Kerr family the
formula of \cite[(8.8)]{AKK} gives $\M_b=4\pi M_0\ell$,
$\area(B)=4\pi(r_+^2-a_K^2)$, with
$2M_0r_+=r_+^2-a_K^2$ and
$\ell=2r_+(r_+^2-a_K^2)/(r_+^2+a_K^2)$.
One again gets $\M_b+\area(B)=4\pi\ell r_+$.
The nontrivial screw holonomy excludes the rotating case from
Theorem~\ref{main} for the flat screw model.

For LeBrun's scalar-flat K\"ahler ALE metrics on $\mathcal O(-k)$,
$k\ge2$, let $E$ be the zero section. Since $E^2=-k$ and
$c_1[E]=2-k$, the compactly supported real lift of $c_1$ equals
$(k-2)\PD[E]/k$. The surface formula of Hein--LeBrun
\cite[Theorem C]{Hein} uses mass normalization $1/(12\pi^2)$ on
the quotient sphere. Multiplication by $3\pi$ converts it to
\eqref{mass} and yields
\[
\M_b=-\frac{k-2}{k}\area(E).
\]
There is no additional cover factor. For $k=2$ the Eguchi--Hanson
metric has zero mass and one admissible lift extends across the bolt.
For $k\ge3$ the unique admissible lift is twisted there.

\subsection{The remaining defect question}
The failure of area control does not decide whether some rod terms
can be dropped in \eqref{akk}. For a product or ALE end with an
admissible character let $S=S(\eps)$ and assume the unbounded axes
are regular for both metrics.

\begin{question}\label{partial}
	Under the hypotheses of \eqref{akk}, if $\vartheta_j\ge0$ for
	$j\notin S$, does one have
	\[
	\M_b(g)-\M_b(g_o)\ge
	2\pi\sum_{j\in S}\int_{\Gamma_j}
	(\vartheta_j-\vartheta_{o,j})\,\dd z\ ?
	\]
\end{question}

The answer is affirmative by \eqref{akk} if the sum of the omitted
integrals is nonnegative. This includes the one-bolt examples with
a twisted finite rod and the case of a smooth equilibrium metric.
The case left open here is that of a negative omitted sum. Nonnegativity of
the defects of $g$ alone does not determine the sign of their
differences from those of $g_o$. The bolt form in \eqref{boltform}
depends on a spinor trace, so replacing it by a logarithmic metric
defect requires an additional argument.

Two analytic questions remain. For the spectral realization it would
be useful to characterize the vanishing of $\K_\Lambda$. For general
metrics without a rotating collar, one needs a trace theorem for the
coupled angular modes. Intersecting twisted sheets or a conical point
of the induced bolt metric introduce separate domain questions.
The mass inequality and the maximal existence theorem require none
of these trace assertions.

\renewcommand{\bibliofont}{\small}

\end{document}